\pdfoutput=1
\documentclass[11pt,a4paper]{article}
\usepackage[margin=26mm,top=24mm,bottom=25mm,headheight=14pt]{geometry}
\usepackage{amssymb}
\input{glyphtounicode}
\usepackage{xcolor}
\usepackage{amsmath,amsthm}
\usepackage{indentfirst}
\usepackage{tikz}
\usetikzlibrary{arrows.meta}
\definecolor{navy}{RGB}{21,65,104}
\usepackage[colorlinks=true,linkcolor=navy,citecolor=navy,urlcolor=navy,
pdftitle={Exact boundary controllability of the one-dimensional full Euler equations for all adiabatic exponents},pdfsubject={Entropy solutions on a fixed material interval},pdfauthor={Yuesheng Zhuo, Zhaobo Liu, Feizheng Huang}]{hyperref}
\allowdisplaybreaks[2]
 \newtheorem{thm}{Theorem}[section]
 \newtheorem{lemma}{Lemma}[section]
 \newtheorem{prop}{Proposition}[section]
 \theoremstyle{definition}
 \newtheorem{defn}{Definition}[section]
 \theoremstyle{remark}
 \newtheorem{remark}{Remark}[section]
 \numberwithin{equation}{section}

\newcommand{\eps}{\varepsilon}
\newcommand{\dd}{\,\mathrm d}
\newcommand{\TV}{\operatorname{TV}}
\newcommand{\Lip}{\operatorname{Lip}}
\newcommand{\cE}{\mathcal E}
\newcommand{\cH}{\mathcal H}
\newcommand{\ind}{\mathbf 1}
\newcommand{\cB}{\mathcal B}

\title{Exact boundary controllability of the one-dimensional full Euler equations for all adiabatic exponents}
\author{Yuesheng Zhuo,\quad Zhaobo Liu\thanks{Corresponding author. Emails:
\href{mailto:yorzenn@gmail.com}{\texttt{yorzenn@gmail.com}} (Y.~Zhuo),
\href{mailto:liuzhaobo@szu.edu.cn}{\texttt{liuzhaobo@szu.edu.cn}} (Z.~Liu),\newline
\href{mailto:1755064921@qq.com}{\texttt{1755064921@qq.com}} (F.~Huang).},\quad and\quad Feizheng Huang\\
\small Institute for Advanced Study, Shenzhen University, Shenzhen, China}
\date{}
\begin{document}
\maketitle
\begin{abstract}
We consider entropy solutions of the one-dimensional full Euler equations for a polytropic gas in Lagrangian coordinates. For every adiabatic exponent $\gamma>1$, controls at both ends steer all sufficiently small BV perturbations of a constant state to a prescribed constant state of strictly higher entropy, in a common time and with arbitrarily small spatial variation. This extends Glass's theorem to $\gamma=5/3$ and disproves his conjecture for $\gamma>5/3$. We join forward and backward evolutions at a stationary state of spatially varying entropy, and estimate the least uniform time to reach a prescribed or datum-dependent constant.
\end{abstract}

\textbf{Keywords:}\quad Boundary control, Euler equations, entropy solutions, shock interactions.

\section{Introduction and main results}\label{sec:main}
We consider a polytropic gas with adiabatic exponent $\gamma>1$ on a material interval $(0,L)$ \cite{Wag}. In Lagrangian coordinates the full Euler equations for the specific volume $\tau>0$, velocity $v$ and specific total energy $E$ read, with pressure $P>0$,
\begin{equation}\label{eq:lag}
 U_t+F(U)_x=0,\qquad U=(\tau,v,E),\qquad F(U)=(-v,P,Pv),\qquad
 P=\frac{\gamma-1}{\tau}(E-v^2/2).
\end{equation}
In primitive variables $w=(\tau,v,P)$ we normalize the physical entropy by $S=\log(P\tau^\gamma)$ \cite[(1.5)]{G14}. We write $S(w)$ or $S(U)$ as appropriate. All states lie in a compact subset of $\{\tau>0,\,P>0\}$ depending only on the data.

Following \cite[Definition~1]{G14}, we leave both boundary traces free, with no bound on their variation in time. These interior traces serve as controls (see \cite{DL} for exterior boundary data).

\begin{defn}[Entropy solution]\label{def:ent}
Let $T>0$. A function $U\in L^\infty(0,T;BV(0,L))\cap C([0,T];L^1(0,L))$ taking values in a compact subset of the physical region $\{\tau>0,\,P>0\}$ is called an \emph{entropy solution} on $(0,T)\times(0,L)$ if it satisfies \eqref{eq:lag} and
\begin{equation}
 \partial_t\cE(U)+\partial_x Q(U)\le0
\end{equation}
in the sense of distributions on $(0,T)\times(0,L)$ for every smooth convex entropy pair $(\cE,Q)$ with $DQ=D\cE\,DF$. Initial and terminal data $U(0)=U_0$ and $U(T)=U_1$ are understood as strong $L^1(0,L)$ traces at $t=0$ and $t=T$.
\end{defn}

Such solutions are Lipschitz in time with values in $L^1(0,L)$ by duality (Section~\ref{sec:entropy}). We ask when all data in a small BV neighbourhood of a constant $\bar w_0$ can be steered to a prescribed constant $\bar w_1$ in a common time, with arbitrarily small spatial variation.

In Eulerian coordinates particles can leave the interval, taking contact discontinuities with them. Glass posed the control problem \cite[Open Problem~4]{G12} and proved exact controllability to constants for all $\gamma>1$ \cite{G14}. In Lagrangian coordinates the same particles remain in $(0,L)$ throughout \cite{Wag}. Since $(-S,0)$ is a convex entropy pair, their entropy cannot decrease. Thus $S(\bar w_1)>S(\bar w_0)$ is necessary, as every neighbourhood of $\bar w_0$ contains constants of higher entropy.

Glass \cite[Theorem~2 and Remark~1.2]{G14} proved sufficiency for $1<\gamma<5/3$ and conjectured that controllability fails for $\gamma>5/3$. When two sufficiently weak shocks of the same family meet, the reflected wave is a rarefaction for $\gamma\le5/3$ and a shock for $\gamma>5/3$ \cite[Theorem~3.4(ii) and Section~7]{CEJ}. Repeated reflections can indeed prevent exact controllability for a $2\times2$ system, as Bressan and Coclite \cite{BC} showed. Does the change of sign at $5/3$ also mark a threshold for the full Euler equations?

\subsection{Main results}
The entropy condition suffices for every $\gamma>1$.

\begin{thm}\label{thm:Glass}
Fix $\gamma>1$, $L>0$ and two constant physical states $\bar w_0,\bar w_1$ with $S(\bar w_1)>S(\bar w_0)$. For every $\eta>0$ there exist $\eps>0$ and $0<T<\infty$ such that every $w_0$ with
\begin{equation}
 \|w_0-\bar w_0\|_\infty+\TV w_0\le\eps
\end{equation}
admits an entropy solution of \eqref{eq:lag} whose primitive variables $w$ belong to $L^\infty(0,T;BV(0,L))\cap\Lip([0,T];L^1(0,L))$ and satisfy
\begin{equation}
 w(0)=w_0,\qquad w(T)=\bar w_1,\qquad \TV w(t)\le\eta\quad(0\le t\le T).
\end{equation}
\end{thm}

\begin{remark}\label{rem:Glass}
This settles $\gamma=5/3$ and disproves the conjecture in \cite[Remark~1.2]{G14} for $\gamma>5/3$.
\end{remark}

We next quantify the minimal uniform control time under a local BV budget. For a reference state $p$ in conserved variables, we use the Euclidean norm, denote evaluation at $p$ by subscripts, write $A\asymp B$ for $C^{-1}B\le A\le CB$ with a uniform constant $C\ge 1$, and impose
\begin{equation}\label{eq:budget}
 U\in C([0,T];L^1(0,L)),\qquad N_p(U(t))\le\rho,\qquad
 N_p(V)=\|V-p\|_\infty+\TV V .
\end{equation}
For uniform control to a free or prescribed constant we take all data with $N_p(U_0)\le\delta$ and impose \eqref{eq:budget}. Let $T_0(\rho,\delta)$ be the infimum of common times for reaching a constant that may depend on the datum.

\begin{thm}\label{thm:L}
The constants below are uniform on compact sets of reference states and independent of $L,\rho,\delta$. There exist $\kappa_0,\rho_0>0$ such that for $0<\delta\le\kappa_0\rho$ and $0<\rho\le\rho_0$,
\begin{equation}\label{eq:Ltime}
 T_0(\rho,\delta)\asymp L(1+\delta/\rho^3).
\end{equation}
For a fixed target with $|U_{\mathrm{tar}}-p|\le\kappa_0\rho$ and $\Delta=S(U_{\mathrm{tar}})-S(p)\ge C_0\delta$, where $C_0$ is sufficiently large, the least uniform time to $U_{\mathrm{tar}}$ is comparable to $L(1+\Delta/\rho^3)$.

Two distinct constants $U_a,U_b$ in the $\kappa_0\rho$-ball can be joined exactly when $\Delta_0=S(U_b)-S(U_a)\ge0$. Their minimum time is then comparable to $L(1+\Delta_0/\rho^3)$. Hence no finite time works for every prescribed target in the $\delta$-ball about $p$, even for constant data in that ball.
\end{thm}

\begin{remark}\label{rem:time}
The factor $\rho^{-3}$ in \eqref{eq:Ltime} comes from the cubic entropy gain across weak shocks \cite[Lemma~6.8 and Section~7]{G14}. The integral rate of production is $O(\rho^3)$, and we use $O(1+\delta/\rho^3)$ or $O(1+\Delta/\rho^3)$ stages of duration $O(L)$ each.
\end{remark}

\subsection{Strategy of the proof and organization of the paper}
By Proposition~\ref{prop:small} it suffices to reach a free constant with controlled variation and entropy gain, then join constants. For the isentropic equations \cite{G07}, making pressure and velocity constant suffices. Here it leaves a stationary entropy profile.

Li and Yu \cite[Theorem~1.3]{LY} proved local exact boundary controllability for a class of linearly degenerate systems with nonzero speeds. For classical solutions, Coron, Glass and Wang \cite{CGW} used the return method \cite{Cor} to make a characteristic speed nonzero along part of a reference trajectory. Here the contact speed vanishes identically.

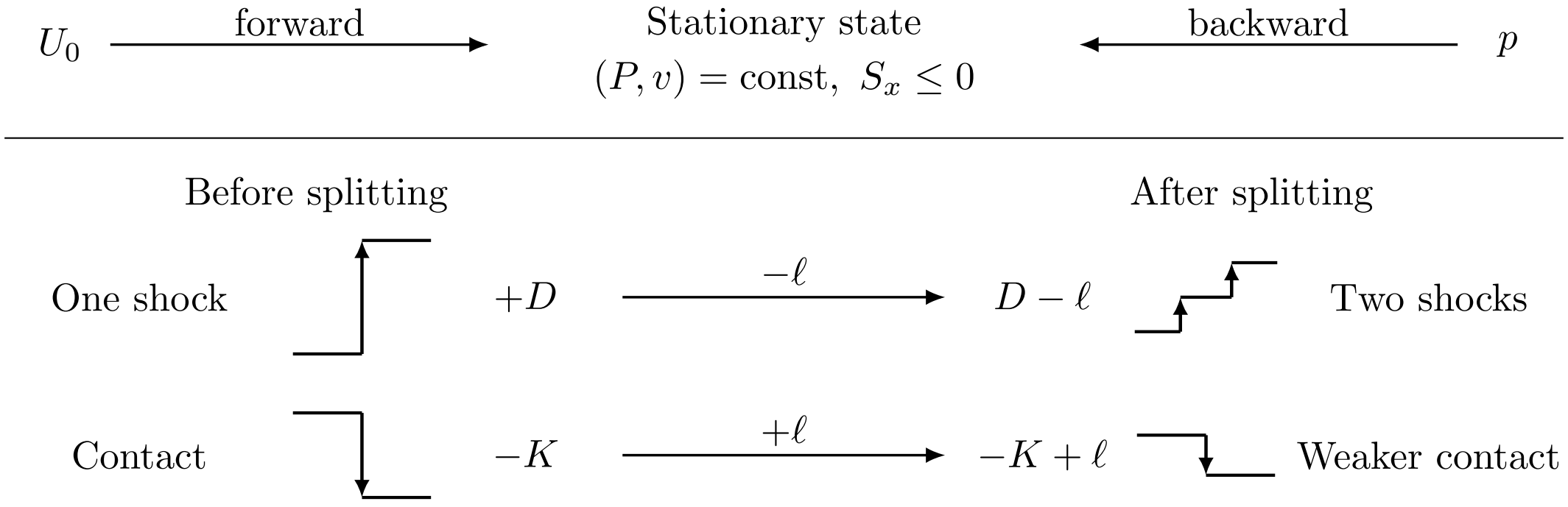
\begin{figure}[htbp]
\centering
\begin{tikzpicture}[font=\small,inner sep=2pt,
  flow/.style={line width=.65pt,-{Latex[length=5pt,width=4pt]}},
  jump/.style={line width=.85pt,-{Latex[length=4.5pt,width=4pt]}},
  level/.style={line width=.8pt}]
 \node at (-6.5,0) {$U_0$};
 \draw[flow] (-6.05,0)--(-2.65,0) node[midway,above] {forward};
 \node at (0,.18) {Stationary state};
 \node at (0,-.31) {$(P,v)=\mathrm{const},\ S_x\le0$};
 \draw[flow] (6.05,0)--(2.65,0) node[midway,above] {backward};
 \node at (6.5,0) {$p$};
 \draw[line width=.4pt] (-7,-.84)--(7,-.84);
 \node at (-4.2,-1.35) {Before splitting};
 \node at (4.2,-1.35) {After splitting};
 \node at (-5.79,-2.27) {One shock};
 \node at (-5.79,-3.69) {Contact};
 \node at (5.79,-2.27) {Two shocks};
 \node at (5.79,-3.69) {Weaker contact};
 \draw[level] (-4.41,-2.78)--(-3.79,-2.78) (-3.79,-1.76)--(-3.17,-1.76);
 \draw[jump] (-3.79,-2.78)--(-3.79,-1.76);
 \node at (-2.32,-2.27) {$+D$};
 \draw[level] (-4.41,-3.31)--(-3.79,-3.31) (-3.79,-4.07)--(-3.17,-4.07);
 \draw[jump] (-3.79,-3.31)--(-3.79,-4.07);
 \node at (-2.32,-3.69) {$-K$};
 \draw[flow] (-1.45,-2.27)--(1.45,-2.27) node[midway,above] {$-\ell$};
 \draw[flow] (-1.45,-3.69)--(1.45,-3.69) node[midway,above] {$+\ell$};
 \node at (2.32,-2.27) {$D-\ell$};
 \node at (2.32,-3.69) {$-K+\ell$};
 \draw[level] (3.15,-2.58)--(3.56,-2.58) (3.56,-2.27)--(4.02,-2.27) (4.02,-1.96)--(4.43,-1.96);
 \draw[jump] (3.56,-2.58)--(3.56,-2.27);
 \draw[jump] (4.02,-2.27)--(4.02,-1.96);
 \draw[level] (3.17,-3.51)--(3.79,-3.51) (3.79,-3.87)--(4.41,-3.87);
 \draw[jump] (3.79,-3.51)--(3.79,-3.87);
\end{tikzpicture}
\caption{The two constructions meet after scaling. The steps illustrate an idealized entropy balance. In backward time, a rightward shock with spatial entropy jump $D=S_R-S_L>0$ splits into two shocks with combined jump $D-\ell$. If an earlier contact has entropy jump $-K$ with $K\ge\ell>0$, we can raise its jump to $-K+\ell$ without changing the sum.}
\label{fig:strategy}
\end{figure}

For the Lagrangian Euler equations, Glass \cite[Section~1.5]{G14} cancels waves at a final strong shock, a step that depends on the sign of the reflected wave. We use the freedom to choose the intermediate entropy profile (Figure~\ref{fig:strategy}). A suitable nonincreasing profile allows acoustic waves to leave smoothly behind a final leftward shock $\Gamma$. The gradient estimate then depends on entropy monotonicity and the traces at $\Gamma$, and holds for all $\gamma>1$.

Which stationary profiles can lead to a constant (see also \cite{AM,AC} on attainable profiles)? Starting from $p$ in reversed time, we split shocks. Strict superadditivity of the entropy gain in the log pressure rise means that the two weaker shocks together produce less entropy. The zero speed of contacts now helps. Crossings of opposite acoustic families leave contacts precisely where shocks will split. Weakening these contacts compensates for the deficit while preserving a nonincreasing terminal profile.

In forward time weaker shocks overtake a leading shock to match this profile up to a constant, removed by scaling. The forward trains also change the waves reaching $\Gamma$ and hence the required drop. Schauder's theorem lets us choose both evolutions together.

Section~\ref{sec:entropy} proves the lower bounds and reduces the problem to local control. We construct the trains in Section~\ref{sec:forward} and match the entropy profiles in Section~\ref{sec:matching}, using the backward evolution constructed in Section~\ref{sec:reverse}.
\section{Preliminaries and entropy estimates}\label{sec:entropy}
We write $x_+=\max(x,0)$ and $\|z\|_*=\|z\|_\infty+\TV z$. The notation $A\lesssim B$ or $B\gtrsim A$ means $A\le CB$. Unless otherwise specified, $C$ may change from line to line and depends only on $\gamma$ and the compact set of states.

\subsection{Wave relations and shock curves}
Setting
\begin{equation}
 q=\log P,\quad u=(q,v),\quad h=\sqrt{P\tau}=e^{\alpha q+\beta S},
 \qquad \alpha=\frac{\gamma-1}{2\gamma},\quad\beta=\frac1{2\gamma},
\end{equation}
we list the families, speeds and strengths for spatial jumps $\Delta q=q_R-q_L$, $\Delta S=S_R-S_L$,
\begin{equation}
 (a,-c,-\Delta q),\qquad(k,0,\Delta S),\qquad(d,c,\Delta q),\qquad c=\sqrt{\gamma P/\tau}.
\end{equation}
Contacts preserve pressure and velocity. Along simple acoustic waves of sign $\epsilon$ ($-1$ for $a$, $+1$ for $d$) and strength $\sigma$ at fixed entropy,
\begin{align}
 \dd q&=\epsilon\dd\sigma,\quad\dd v=(h/\sqrt\gamma)\dd\sigma,\quad
 \dd(\epsilon c)=(1-\alpha)c\dd\sigma,\label{eq:simple}\\
 \mathcal Z_\pm&=v\pm P/(\alpha c),\qquad\dd\mathcal Z_\pm=\dd v\pm\dd P/c .
\end{align}
Primes on state variables denote values after passage of the shock. With $s$ its speed and $b=q'-q$, eliminating velocity via $s^2(\tau-\tau')=P'-P$ gives
\begin{equation}\label{eq:hug}
 \frac{P'\tau'-P\tau}{\gamma-1}=\frac{P'+P}{2}(\tau-\tau'),\qquad
 s^2\tau'/\gamma=(1-\alpha)P+\alpha P'.
\end{equation}
Interchanging states yields the other volume, whence
\begin{align}\label{eq:chi}
 \chi(b)&=\sqrt{\alpha+(1-\alpha)e^b},\qquad
 d(b)=(\gamma+1)b+2\gamma\log\frac{\chi(-b)}{\chi(b)},\\
 s&=\epsilon c\,\chi(b)=\epsilon c'\chi(-b),\qquad
 v'=v+(P'-P)/s,\qquad S'=S+d(b).\label{eq:shock}
\end{align}
For compressive shocks of strength $-b<0$ (so $b>0$), differentiating near zero gives
\begin{equation}\label{eq:cube}
 d'(b)=1-\frac1{\chi(b)^2\chi(-b)^2},\qquad
 d(b)\asymp b^3,\quad d'(b)\asymp b^2,\quad 0<d''(b)\lesssim b .
\end{equation}

\subsection{Entropy admissibility and lower bounds}
\begin{lemma}\label{lem:adm}
Let $U$ be a weak solution of \eqref{eq:lag} in $L^\infty(0,T;BV(0,L))\cap C([0,T];L^1(0,L))$ with $N_p(U(t))\le\rho$ for small $\rho>0$. Then $U\in\Lip([0,T];L^1(0,L))$, and $U$ is an entropy solution in the sense of Definition~\ref{def:ent} if and only if $D_t S(U)\ge0$ in distributions on $(0,T)\times(0,L)$. In that case, $\cH^1$-almost every jump satisfies Liu's (equivalently Lax's) condition, interior cones preserve constant states, and
\begin{equation}\label{eq:intS}
 0\le D_t S\lesssim \rho^2|D_x q|,\qquad
 \int_0^L(S(T)-S(0))\dd x\lesssim \rho^2\int_0^T\TV q(t)\dd t\lesssim T\rho^3 .
\end{equation}
\end{lemma}

\begin{proof}
In conserved variables,
\begin{equation}
 -S=-(\gamma-1)\log\tau-\log\big((\gamma-1)(E-v^2/2)\big),\qquad DS\,DF=0 .
\end{equation}
With internal energy $e=E-v^2/2$, the Hessian of $-S$ acts on $(\xi_1,\xi_2,\xi_3)$ as
\[
 (\gamma-1)\xi_1^2/\tau^2+\xi_2^2/e+(\xi_3-v\xi_2)^2/e^2 .
\]
Hence $-S$ is uniformly convex on the convex hull of the compact set of states considered here, so relative entropy controls the quadratic relative flux and interior cones preserve constant states \cite[Theorem~5.2.1]{Daf}. Duality bounds the time Lipschitz constant by $\sup_t\TV F(U(t))$.

Since $(-S,0)$ is a smooth convex entropy pair, any entropy solution satisfies $D_t S\ge0$. Conversely, assume $D_t S\ge0$. By Vol'pert's rule \cite{Vol}, \cite[Theorem~3.96]{AFP}, the identity $DQ=D\cE\,DF$ cancels diffuse terms and conservation excludes horizontal jumps. By \eqref{eq:shock}--\eqref{eq:cube}, $D_t S\ge0$ selects contacts and compressive shocks. For fixed $U_L$, the shock speeds $-c_L\chi(b)$ and $c_L\chi(-b)$ decrease for $b>0$, yielding Liu's condition \cite{Liu}, \cite[(A2)]{BD} at $\cH^1$-almost every jump, here equivalent to Lax's condition \cite{Lax}, \cite[Theorem~8.4.2]{Daf}. Writing $[g]=g(W)-g(U_L)$ along the right state $W(b)$ and differentiating $[F]=s[U]$ as in \cite[(8.5.8)]{Daf} gives
\[
 ([Q]-s[\cE])'=s'(b)\{\cE(U_L)-\cE(W)-D\cE(W)(U_L-W)\}\le0 .
\]
The defect vanishes at zero strength and identically on contacts \cite[Theorem~8.5.2]{Daf}, so all convex entropy inequalities hold. Finally, on shocks the entropy production density relative to $|D_x q|$ is $|s|d(b)/b$, which yields \eqref{eq:intS} by \eqref{eq:cube}.
\end{proof}

\begin{proof}[Proof of the lower bounds in Theorem~\ref{thm:L}]
For $T_0$ we start from $p$ and increase $S$ by $\kappa\delta$ on $(0,L/2)$ at fixed $P,v$, with $\kappa>0$ small. To reach a constant, the other half must gain at least as much per particle. Thus \eqref{eq:intS} gives $T\gtrsim L\delta/\rho^3$. For $p$ to $U_{\mathrm{tar}}$ and $U_a$ to $U_b$, the integral gains $L\Delta$ and $L\Delta_0$ give the corresponding bounds.

Let $c_{\max}$ bound the cone speed in Lemma~\ref{lem:adm}. Each initial constant on $(a,b)$ persists a.e.\ on $(a+c_{\max}T,b-c_{\max}T)$. For $T<L/(4c_{\max})$ both halves retain distinct values on sets of positive length, and a constant datum cannot reach a different constant for $T<L/(2c_{\max})$. 

For feasible times $T_\nu$ decreasing to their infimum $T_{\inf}$, extend each solution by its terminal constant to $T_1$. For each datum, BV compactness and the uniform time Lipschitz bound give a subsequence converging in $C([0,T_1];L^1)$. The limit retains the budget and entropy inequalities and at $T_{\inf}$ equals the limit of the terminal constants.
\end{proof}

\subsection{Reduction to local control}\label{sub:reduce}

\begin{prop}\label{prop:small}
Uniformly for $p$ in a compact set of physical states, there are $\mu_0,C>0$ such that for all sufficiently small $b>0$ and integers $j\ge1$ with $jb^2\le \mu_0$, each datum satisfying $N_p(U_0)\le \mu_0 jb^3$ can be steered to a constant in time at most $CjL$, with
\begin{equation}\label{eq:localbounds}
 \sup_t N_p(U(t))\le Cb,\qquad\sup_t\|S(U(t))-S(p)\|_\infty\le Cjb^3 .
\end{equation}
\end{prop}

\begin{proof}[Proof of Theorem~\ref{thm:Glass} and the upper bounds in Theorem~\ref{thm:L}]
Fix an internal budget $r=\kappa\rho$ with a small uniform constant $\kappa>0$ so that intermediate $O(r)$ oscillations stay within $\rho$, and then take $\kappa_0,\rho_0$ small. With
\begin{equation}
 j=\lceil\delta/r^3\rceil,\quad b=(\delta/(\mu_0 j))^{1/3}\le \mu_0^{-1/3}r,\quad
 jb^2\le \mu_0^{-2/3}(\delta^{2/3}+\delta/r)\le \mu_0
\end{equation}
for small $\kappa_0,\rho_0$, Proposition~\ref{prop:small} gives the bound on $T_0$ and a constant within $O(r)$ of $p$. For large $C_0$, \eqref{eq:localbounds} leaves a gain $\Delta_0\in[0,2\Delta]$ to $U_{\mathrm{tar}}$.

To join constants within $O(r+\kappa_0\rho)$ of $p$, we use $k=\lceil\Delta_0/d(r)\rceil$ shocks if $\Delta_0>0$ and none otherwise. Strict monotonicity gives a common log pressure rise $b_{\mathrm{sh}}\in(0,r]$ with $d(b_{\mathrm{sh}})=\Delta_0/k$ when $k>0$. We reset pressure and velocity after each shock. At fixed entropy we adjust $\mathcal Z_+,\mathcal Z_-$ in turn by smooth monotone ramps of length $L$ with constant tails outside the respective inlets. Speed gradients of order $r/L$ by \eqref{eq:simple} preclude shocks during the $O(L)$ crossing. Waiting at the terminal constant equalizes the times. This gives both remaining upper bounds within budget.

For Theorem~\ref{thm:Glass}, choose $\rho$ to meet the bound $\eta$. Subdivide the segment in $(\log P,v,S)$ into steps of size at most $\kappa_0\rho$ in $U$. Entropy increases at each step, so Theorem~\ref{thm:L} applies with $\delta$, then $\eps$, small enough at the first step.
\end{proof}
\section{Forward construction}\label{sec:forward}
In Sections~\ref{sec:forward}--\ref{sec:reverse} we scale space and time by $L$, so the interval is $(0,1)$.
\subsection{Acoustic waves on a Cauchy interval}\label{sec:cauchy}

For the Cauchy problem on the line we use the small BV semigroup of Bressan, Crasta and Piccoli \cite{BCP}. Its trajectories can also be obtained by vanishing viscosity \cite{BB}. For solutions taking values in the semigroup domain, uniqueness follows from Liu admissibility \cite{BD} or, in the presence of a strictly convex entropy, from the corresponding entropy inequality \cite{BG}.

The symmetry
\begin{equation}\label{eq:units}
 (t,\tau,v,P)\longmapsto
 (\sqrt{\lambda/\mu}\,t,\lambda\tau,\sqrt{\lambda\mu}\,v+z,\mu P),
 \qquad \lambda,\mu>0,\quad z\in\mathbb R
\end{equation}
shifts entropy by a constant. With $\lambda=\gamma/\tau_p$, $\mu=1/P_p$ and $z=-\sqrt{\lambda\mu}\,v_p$, $p$ becomes $(\gamma,0,1)$ in primitive variables, with $c=1$. In the conserved variables this affine map has a Lipschitz constant $C\ge1$ uniform for $p$ in compact sets. Thus an initial radius $\mu_0jb^3/C$ suffices to ensure the normalized bound $\mu_0jb^3$. We sample on refining partitions of an interval $J$, $|J|\le4$, retaining prescribed jumps and extending by $p$ outside. A contact suffices for equal $u$, so smooth dependence gives, with norms on $J$ including the jumps to $p$ at the endpoints,
\begin{equation}\label{eq:initialstrength}
 \sum_{\text{all waves}}|\sigma|\lesssim V_0,\quad
 \sum_{\text{acoustic}}|\sigma|\lesssim A_0,\quad
 V_0=N_p(U(0)),\quad A_0=\|u(0)-u_p\|_* .
\end{equation}
We solve the small BV problem of Glimm \cite{Gli} by front tracking \cite{B92}. Baiti and Jenssen \cite{BJ} select the solver by the product of the incoming strengths. Here we use the generation order of \cite[Definition~4.2 and (P)]{BLN}. Initial fronts have order one, and incoming families keep their orders (taking the minimum at mergers). When both orders lie below the integer cutoff $K\ge1$, we solve accurately and assign new families the larger order plus one; otherwise we reorder or add strengths and carry the residual at nonphysical speed $2$, preserving physical strength and updating the residual at later crossings.

Rarefaction fans are split only at birth (including time $0$) into steps of size at most $\eta_{\mathrm f}$. For binary meetings we fix contacts and perturb acoustic speeds by at most $\eta_{\mathrm f}$ within $[3/4,5/4]$ in modulus, keeping each step between its characteristic speeds just below the right one. Since shock gaps agree to first order by \eqref{eq:shock}, we may require each shock path $x=X(t)$ to satisfy
\begin{equation}\label{eq:laxgap}
 \epsilon c_R+\tfrac14|c_L-c_R|\le X'\le\epsilon c_L-\tfrac14|c_L-c_R|.
\end{equation}
We divide physical fronts of mass $|\sigma|$ into portions, measuring residuals by the jump norm. We retain the maximal mass of each family and sign. For incident masses $l,m$, corrections cost $Clm$ by $C^{1,1}$ regularity and vanishing on both axes. We count only excess mass born after time zero. Its cumulative values just before and after the current interaction are $B$ and $B'$, respectively. Portions meet at most once by separation or merger, and initial contacts never meet. Hence
\begin{equation}\label{eq:births}
 B'+\sum lm\le C(V_0+B)(A_0+B)\le C'V_0A_0
\end{equation}
by induction for small data and large $C'$, summing over all interactions through the current one. At fixed mesh finitely many paths start and inherited paths never split. Each new family arises from two lower orders meeting once and yields finitely many fronts. Induction up to $K$ gives finiteness since each residual overtakes each physical path at most once.

Each portion keeps its birth weight $2^k$ for order $k$ ($K+1$ for residuals). Inherited orders never rise, so a birth has at most twice the weight per unit mass of any portion on the higher-order front. The weighted mass $\widehat B$ born at positive times thus satisfies
\[
 \widehat B\le C(V_0+\widehat B)(V_0+B).
\]
Absorption on finite prefixes yields $\widehat B\lesssim V_0^2$, hence residual strength $O(2^{-K}V_0^2)$ including later increments. Fan steps remain below $\eta_{\mathrm f} e^{CV_0}$ since transverse portions cross once with factors $1+Cm$ and cancellation dominates the quadratic correction.

By \eqref{eq:simple} the acoustic fields are genuinely nonlinear and the contact field is linearly degenerate. Since $U-p$ has compact support, the bounds $O(V_0)$ on total strength and $O(V_0^2)$ on the interaction potential put the perturbation $U-p$ in the semigroup domain \cite[(2.23)]{BLY}. By equivalence of strengths, the tolerance for speeds, fans and residuals in \cite[Definition~2]{BLN} tends to zero as the initial mesh and $\eta_{\mathrm f}$ vanish and $K\to\infty$.

For two approximations with initial data $U_0,\widetilde U_0$, let $\eps$ be the larger tolerance. By the estimate of Bressan, Liu and Yang \cite[(2.26)]{BLY}, their $L^1$ distance on bounded time intervals is at most $C(\|U_0-\widetilde U_0\|_1+\eps t)$. This gives a common limit, Lipschitz in the initial data \cite[Theorem~2]{BLY}.

\subsection{Transverse traces}
We extend a Lipschitz function $\Gamma:\overline J\to(0,8]$ constantly outside $J$. We write $U|_\Gamma$ for the common $L^1(J)$ limit of the averages of $U(\Gamma(x)\pm r,x)$ over $0<r<\ell$ as $\ell\downarrow0$.
\begin{lemma}\label{lem:pass}
For small $V_0$, suppose $1-\Gamma'(X(t))\dot X(t)\ge\kappa>0$ a.e.\ along all moving fronts of the approximations, with a common $\kappa$. Then the trace $U|_\Gamma$ depends continuously in $L^1(J)$ on the initial data in $L^1$ and satisfies, on $J$ with $T_*=6$,
\begin{equation}\label{eq:pass}
 \|S|_\Gamma-S(0)\|_*\lesssim A_0^3,\qquad
 \|u|_\Gamma-u_p\|_*\lesssim
 \begin{cases}A_0V_0&\min\Gamma\ge T_*,\\ A_0&\text{otherwise}.\end{cases}
\end{equation}
For a given direction, $S_{\mathrm{sh}}(x)$ denotes the sum of the gains $d(b)$ over shocks crossing $x$. We follow each shock through ordinary crossings up to $\Gamma$ or a designated front that it meets transversally. If $R$ is the sum of the initial mass of these shocks and the mass added at births, then $\|S_{\mathrm{sh}}\|_*\lesssim R^3$ after extension by zero.
\end{lemma}
\begin{proof}
We may take $\kappa\le1$. In each approximation $t-\Gamma(X(t))$ increases at rate at least $\kappa$. For $0<\ell<\inf_J\Gamma$ each portion thus spends at most $2\ell/\kappa$ within vertical distance $\ell$ of the graph. Summing swept lengths times jumps gives $\|U(\Gamma(\cdot)+r,\cdot)-U|_\Gamma\|_1\le CV_0\ell/\kappa$ for $|r|\le\ell$. For two approximations with $V_0$ the larger initial norm, averaging over $0<r<\ell$ gives
\begin{equation}\label{eq:tracecont}
 \|U|_\Gamma-\widetilde U|_\Gamma\|_1
 \le CV_0\ell/\kappa+\ell^{-1}\iint |U-\widetilde U|\dd x\dd t ,
\end{equation}
on the layer $x\in J$, $\Gamma(x)<t<\Gamma(x)+\ell$. Semigroup continuity and then $\ell\downarrow0$ give trace convergence and continuity. At fixed $\ell$, space-time $L^1$ convergence passes the averaged bound on both sides to the limit. Thus for smooth $(A,B)$ the layer average of $A(U)-\Gamma'B(U)$ from a linear cutoff in $t-\Gamma(x)$ converges in $L^1(J)$ to $A(U|_\Gamma)-\Gamma'B(U|_\Gamma)$.

After zero extension the variation of $S_{\mathrm{sh}}$ is twice its total decrease. At each vertex, including stops, let $l,m$ and $z$ be incoming and outgoing shock moduli in the chosen direction, with absent or stopped outgoing shocks counted as zero. Superadditivity and \eqref{eq:cube} give
\begin{equation}\label{eq:gain}
 \|S_{\mathrm{sh}}\|_*\lesssim \sum(d(l+m)-d(z))_+
 \lesssim R^2\sum(l+m-z)_+\lesssim R^3 ,
\end{equation}
counting losses once. Nonphysical crossings cost at most twice the integrated residual strength in $L^1$, and translating the graph slightly avoids vertices. Applying \eqref{eq:gain} with $R\lesssim A_0$ from \eqref{eq:births} and lower semicontinuity gives the entropy bound in \eqref{eq:pass}. By time $T_*$, every surviving initial acoustic portion has travelled at least $6(3/4)>|J|$ and left $J$, so only births contribute to acoustic variation there. Summing $v\pm q$ from the left and right tails meets only leftward or rightward surviving initial portions, costing $O(V_0|\sigma|)$ each by tangency $\dd v=\mp\dd q$ at $p$; earlier, all acoustic portions cost $O(A_0)$, giving the second bound in \eqref{eq:pass}.
\end{proof}
\subsection{Modulating a shock by a train of weaker shocks}\label{sec:train}
Let $\bar z_i$ denote the mean over the middle half $[(i-\tfrac34)/N,(i-\tfrac14)/N]$ of cell $i$ ending at $x_i=i/N$ ($1\le i\le N$, $N\ge2$). With the sum of Euclidean norms on $\Delta z=(\Delta_i z)_{1\le i<N}$, small errors in absorption position are harmless since for $1\le i,j<N$
\begin{equation}\label{eq:unitstep}
 \Delta_i z=\bar z_{i+1}-\bar z_i,\quad \|\Delta z\|_1\le\TV z,\qquad
 \Delta_j\ind_{\{x>y\}}=\delta_{ij}\quad\text{if }|y-x_i|<1/(4N).
\end{equation}
Fix $C_{\mathrm{in}}\ge1$ and take $\mu_0$, then $b$, sufficiently small depending on $C_{\mathrm{in}}$. We set $U(0)=U_{\mathrm{in}}$ on $(0,1)$ with $N_p(U_{\mathrm{in}})\le C_{\mathrm{in}}\mu_0 b$, and $U(0)=p$ outside $[-3,1]$. On $[-3,0)$ we prescribe a train with amplitudes $w_i$ at $-\ell_i$, $1\le i<N$,
\begin{equation}\label{eq:train}
 S=S_p,\qquad q=v=b+\sum_i w_i\ind_{x<-\ell_i},\qquad
                   0\le \ell_1\le\cdots\le \ell_{N-1}\le1/2 .
\end{equation}
\begin{lemma}\label{lem:train}
Let $w_i\ge0$ and $\sum_i w_i\le\sqrt{\mu_0}\,b$. For \eqref{eq:train}, with $S_{\mathrm{in}}=S(U_{\mathrm{in}})$, we have on $(0,1)$ for $0\le t\le T_*$
\begin{equation}\label{eq:trainoutput}
 \sup_{t\le T_*} N_p(U(t))\lesssim b,\qquad
 \|S(t)-S_{\mathrm{in}}\|_*\lesssim b^3,\qquad \|u(T_*)-u_p\|_*\lesssim b^2.
\end{equation}
There is a continuous map of the position simplex into itself, jointly continuous in the data and train amplitudes, whose fixed points satisfy
\begin{equation}\label{eq:pulseres}
 \sum_i\left|\Delta_i(S(T_*)-S_{\mathrm{in}})-d'(b)w_i\right|\le C\mu_0 b^3 .
\end{equation}
Reflection of space and velocity gives the symmetric right-sided result with reversed difference order and sign.
\end{lemma}
\begin{proof}
If $C_{\mathrm{in}}\mu_0\le1$, then $V_0\lesssim b$ uniformly in $C_{\mathrm{in}}$. Lemma~\ref{lem:pass} on horizontal slices gives \eqref{eq:trainoutput} with the same uniformity. The constant in \eqref{eq:pulseres} may depend on $C_{\mathrm{in}}$. Reflection $(x,v)\mapsto(1-x,-v)$ gives the other direction.

\noindent\emph{Step 1 (Main shock and markers).}
In approximation $k$, the main shock $X_k$ and the trailers have absolute strengths $b$ and $w_i$ to first order, with strengths added when the waves coincide. Up to time $2$ the returning fan stays left of $-1/2$. To its right, input, scattering, quadratic errors and cancellations cost $O(\mu_0 b)$ by \eqref{eq:births}. Summing from the right using \eqref{eq:shock} gives, ahead of $X_k$ and behind it as far as the fan,
\begin{equation}
 \begin{aligned}
 u_{\mathrm{ahead}}&=O(\mu_0 b),& u_{\mathrm{behind}}&=(b,b)+O(\sqrt{\mu_0}\,b),\\
 \dot X_k&=\chi(b)+O(\sqrt{\mu_0}\,b),& c_{\mathrm{behind}}&=\chi(2b)+O(\sqrt{\mu_0}\,b).
 \end{aligned}
\end{equation}
By the pressure gap and $L^1$ convergence, $X_k\to X$ uniformly. In the limit solution we average $c$ behind each marker so that its velocity is continuous in position even at shocks:
\begin{equation}\label{eq:markers}
 \dot Y_i=\frac1\nu\int_{Y_i-\nu}^{Y_i}c(t,x)\dd x,\qquad
 Y_i(t_i)=x_i=X(t_i),\qquad \nu=b^2/N .
\end{equation}
For gaps up to $1/4$ the averaging interval stays between fan and shock. Since $t_i<4/3$, continuation gives
\begin{equation}\label{eq:markergap}
 X-Y_i\asymp b(t_i-t),\qquad 0\le X-Y_i<1/4\qquad(0\le t\le t_i).
\end{equation}
By uniqueness, later markers trail the earlier ones. Thus $(\ell_i)_i\mapsto(-Y_i(0))_i$ maps the simplex into itself. Semigroup continuity gives joint continuity in the positions, data and amplitudes.

\noindent\emph{Step 2 (Marking deflected trailers).}
At a fixed point we track, for each $k$, the initial rightward shock portions surviving to time $2$. We cancel facing portions and preserve order at mergers and absorptions. Outside the returning fan, rightward rarefaction births (including time $0$) total $R_f=O(\mu_0 b)$, as do losses by \eqref{eq:births} and cancellation. To exclude trailer portions deflected from their markers by rightward rarefactions, we mark a survivor if at some time between meetings a closed interval extending right from it contains less surviving shock mass than $8$ times the rarefaction mass from $R_f$ still present there. Taking such an interval for the leftmost mark, discarding its marks, and repeating with the remaining ones, which lay strictly to its right at that time, charges no rarefaction portion twice, since opposite signs cannot exchange order while alive. Adding the symmetric test on the left bounds the marked mass by $16R_f$.

\noindent\emph{Step 3 (Unmarked trailers and absorption).}
We follow an unmarked portion at $\xi(t)$ until absorption or $t_i$, whichever comes first. Between $\xi$ and any point of the averaging interval let $r_+,r_-$ denote the total rightward rarefaction and shock masses, excluding the carrying shock of modulus $m$. The fan stays left, hence
\[
 8r_+\le r_-+m .
\]
With $k_\pm=1-\alpha\pm Cb$, whenever $|Y_i-\xi|>\nu$ the averaging interval lies on one side of $\xi$; summing $\Delta c=(1-\alpha+O(b))\sigma$ from the corresponding trace and applying \eqref{eq:laxgap} bounds the rightward-wave contribution to the growth of the distance by
\[
 k_+r_+-k_-r_--\tfrac14 k_-m\le (k_+-2k_-)r_+\le0 .
\]
Integrating the derivative of $(|Y_i-\xi|-\nu)_+$ from zero to the stopping time gives, with $D$ the maximum distance so far and $[U]_Z$ the spatial jump at transverse front $Z$,
\begin{equation}
 D\le\nu+C\int\sum_{|Z-\xi|\le D+\nu}|[U]_Z|\dd t+o(1)
 \le\nu+Cb(D+\nu)+o(1) ,
\end{equation}
since transverse portions, including residuals, spend at most $C(D+\nu)$ in the strip. Averaging costs the space-time $L^1$ error in $c$ divided by $\nu$, giving $D\le2\nu+o(1)$ as $k\to\infty$ at fixed $b,N$. For early absorption we use \eqref{eq:markergap}. Otherwise the trailer has modulus $O(\sqrt{\mu_0}\,b)$ and the state ahead differs by that order from the state just behind $X_k$, giving excess speed $\asymp b$. Thus absorption occurs before time $2$ at a point $y$ satisfying
\begin{equation}
 |y-x_i|\le C(2\nu+o(1))/b<1/(4N).
\end{equation}

\noindent\emph{Step 4 (Modulated entropy estimate).}
At each interaction of the main shock before it leaves $(0,1)$, let $r_{\mathrm{abs}}$ be the absorbed unmarked mass surviving to time $2$ and $[\cdot]$ the outgoing minus the incoming value. For the main shock modulus $m$, the $O(\mu_0 b)$ total discrepancy and \eqref{eq:cube} give, with the last implied constant allowed to depend on $C_{\mathrm{in}}$,
\begin{equation}
 \sum |[d(m)]-d'(b)r_{\mathrm{abs}}|\lesssim b^2\sum\big(|[m]-r_{\mathrm{abs}}|+\sqrt{\mu_0}\,r_{\mathrm{abs}}\big)\lesssim \mu_0 b^3 .
\end{equation}
Each retained step affects only its intended difference by \eqref{eq:unitstep}, and the main shock exits by time $2$. In applying \eqref{eq:gain} to the remaining shocks ($R\lesssim \sqrt{\mu_0}\,b$), we stop each trailer at absorption by $X_k$. Passing to the limit in the cell averages at fixed $N$ gives \eqref{eq:pulseres}.
\end{proof}
\section{Matching the two evolutions}\label{sec:matching}

Given $\mathbf a\in\mathbb R^{N-1}$ with $\|\mathbf a\|_1\le\sqrt{\mu_0}\,b$, we send $j$ successive pairs of trains starting from $U_0$. Each pair has amplitudes $(a_i)_+$ from the left, then $(-a_{N-i})_+$ from the right. In the coordinates $(u,S)$ we sum the entropy increments in \eqref{eq:trainoutput} and use the most recent bound on $u$ to obtain at each launch
\begin{equation}
 \|S-S_p\|_*\lesssim jb^3,\qquad N_p(U_{\mathrm{in}})\le C(b^2+jb^3)\le 2C\mu_0 b .
\end{equation}
As $jb^2,b\le\mu_0$, fixing $C_{\mathrm{in}}\ge 2C$ before $\mu_0,b$ closes the induction. To reduce the drop to $O(b^6)$ we apply Lemma~\ref{lem:pass} five times with tails $p$, resetting time at the last pass and stopping on
\begin{equation}\label{eq:trace}
 \Gamma(x)=T_*+(1-x)/\chi(b),\qquad
 \|u(U_\Gamma)-u_p\|_*\lesssim b^2(\mu_0 b)^5,\qquad U_\Gamma=U|_\Gamma .
\end{equation}
Since $\chi(b)=1+(1-\alpha)b/2+O(b^2)$ and $c=1+O(\mu_0b)$, for small $\mu_0$ then small $b$ we have $\chi(b)-c\ge(1-\alpha)b/4$, ensuring transversality for speed errors $o(b)$. Each pass contracts by $C\mu_0b$ with entropy error at most $Cb^6$ in $\|\cdot\|_*$. On the whole of cell $i$ we take the incoming state to be the mean $(\bar q_i,\bar v_i,\bar S_i)$ of the trace variables over its middle half. With $P=e^{\bar q_i}$, $S=\bar S_i$ and $c$ evaluated at this state, the shock speed $-\chi(b)$ determines the log pressure rise $\xi>0$ and the outgoing state by
\begin{equation}
 c\chi(\xi)=\chi(b),\quad |\xi-b|\lesssim \mu_0 b,\quad
 S'=S+d(\xi),\quad \TV d(\xi)\lesssim b^2\TV U_\Gamma .
\end{equation}
On the uniform partition
\begin{equation}
 \bigcup_r I_r=[-1/8,9/8],\qquad I_r=[y_r-\omega/2,y_r+\omega/2],\qquad 1/\omega\in8N\mathbb N ,
\end{equation}
we give weight zero to cells outside the gaps between middle halves. For each of the $1/(2N\omega)$ cells $I_r\subset[(i-\tfrac14)/N,(i+\tfrac14)/N]$, $1\le i<N$, we set
\begin{equation}\label{eq:gapweights}
 W_{0r}=\frac{2N\omega}{\mu_0 b}|\Delta_i u(U_\Gamma)|\le\sqrt\omega,\qquad
 \sum_r W_{0r}\le\frac{\TV u(U_\Gamma)}{\mu_0 b}\lesssim \mu_0^4 b^6
\end{equation}
for fixed $N$ and small $\omega$. We fix a large integer $H$ first.
\begin{prop}\label{prop:back}
For fixed $N$ and sufficiently small $\omega$, the weights in \eqref{eq:gapweights} parametrize a continuous family of self-maps of a common nonempty compact convex set. Each fixed point gives a backward approximation from $p$ with the bounds in \eqref{eq:localbounds} for $j=1$. At $s=H$, pressure and velocity are constant and the entropy $S_*=S(H,\cdot)$ satisfies
\begin{equation}\label{eq:reverse}
 \TV_{(0,1)} S_*\le Cb^6,\qquad -\partial_x S_*\ge W_{0r}/\omega\quad\text{on } I_r\cap(0,1).
\end{equation}
As $N$ tends to infinity and the fine mesh tends to zero sufficiently fast, a subsequence converges in $C([0,H];L^1)$ to an entropy solution in physical time.
\end{prop}

\begin{proof}[Proof of Proposition~\ref{prop:small} assuming Proposition~\ref{prop:back}]
\noindent\emph{Step 1 (Schauder coupling and matching).}
With $\Delta$ as in \eqref{eq:unitstep}, we seek $\Delta S'=\Delta S_*$. On the product of the amplitude ball, the position simplices and the trial set of Proposition~\ref{prop:back}, we update positions by the marker map and backward paths and masses with the trace weights. For trial paths and masses we read $S_*=\log Z_{33}(H,\cdot)$ from \eqref{eq:space} and project $\mathbf a+\Delta(S_*-S')/(jd'(b))$ radially onto the ball. Lemmas~\ref{lem:pass} and~\ref{lem:train} and Section~\ref{sec:motion} give continuity. At a Schauder fixed point, \eqref{eq:pulseres}, the five passes and the shock give
\begin{equation}
 \|\Delta S'-\Delta S_*-j d'(b)\mathbf a\|_1\lesssim \mu_0 jb^3+b^6+b^2\TV U_\Gamma\lesssim\mu_0 jb^3 .
\end{equation}
Thus the unprojected vector has norm at most $C\mu_0 b<\sqrt{\mu_0}\,b$ for small $\mu_0$, so projection is inactive and $\Delta S'=\Delta S_*$. By monotonicity the drop between middle means dominates the drop across the intervening gap. Integrating \eqref{eq:reverse} gives
\begin{equation}
 -\Delta_i S'=-\Delta_i S_*\ge|\Delta_i u(U_\Gamma)|/(\mu_0 b),\qquad \TV S'\lesssim b^6 .
\end{equation}

\noindent\emph{Step 2 (Smooth exit behind $\Gamma$).}
At fixed speed, \eqref{eq:hug} gives $S'=\log P'+\gamma\log((1-\alpha)P+\alpha P')+\mathrm{const}$, whose pressure derivatives are comparable to one; since incoming pressure accounts for at most half the drop, $-\Delta_i P'\asymp-\Delta_i S'$. Momentum balance and~\eqref{eq:shock}~yield
\begin{equation}\label{eq:outvelocity}
 \TV v'\lesssim b^6,\qquad
 \Delta_i v'\ge(1/\chi(b)-C\mu_0 b)|\Delta_i P'|,\qquad c'=\chi(b)/\chi(-\xi)\ge\chi(b)+C^{-1}b .
\end{equation}
We extend $(v',P',S')$ by constants and smooth with a common nonnegative mollifier of integral one supported within a quarter cell. The sound speed $c$ of the smoothed state differs from $c'$ by $O(b^6)$, leaving $1/c\le1/\chi(b)-\kappa b$ for $\kappa>C\mu_0$ once $\mu_0$, then $b$, are small. Positivity gives $\widetilde S_x\le0$ and
\[
 \widetilde v_x\ge(1/\chi(b)-C\mu_0 b)|\widetilde P_x|\ge|\widetilde P_x|/c \qquad\text{on }\Gamma.
\]
Behind the shock we extend $\Gamma$ affinely outside $[0,1]$ and take $t-\Gamma(x)$ as time, with $S=\widetilde S(x)$. In the next two identities we use the original coordinates and differentiate traces along $\Gamma$.
\begin{equation}
 \zeta_\epsilon=\epsilon/c,\qquad g_\epsilon=-v_t-\zeta_\epsilon P_t,\qquad
 (\zeta_\epsilon-\Gamma')g_\epsilon\big|_\Gamma=\widetilde v_x+\zeta_\epsilon\widetilde P_x\ge0.
\end{equation}
The positive oblique speeds $1/(\zeta_\epsilon-\Gamma')$ yield a local solution by characteristics. As long as $1/\chi(b)-1/c\ge\kappa b/2$, both oblique speeds stay positive. Along the characteristic of sign $\epsilon$, the identity $\dd\mathcal Z_\epsilon=\beta(\mathcal Z_\epsilon-v)\dd S$ bounds the invariant's change by $C\TV\widetilde S$; inversion keeps pressure and velocity oscillations $O(b^6)$, preserving the margin. Differentiating $P_x=-v_t$ and $v_x=-\zeta_\epsilon^2P_t$ gives
\begin{equation}
 (\partial_x+\zeta_\epsilon\partial_t) g_\epsilon=(\zeta_\epsilon\partial_t\zeta_\epsilon-\partial_x\zeta_\epsilon)P_t
 =\left(\tfrac{1-\alpha}{2P}g_\epsilon-\tfrac\beta2 S_x\right)(g_{-\epsilon}-g_\epsilon).
\end{equation}
As $S_x\le0$, comparison keeps both gradients between zero and their common initial maximum. Their sum and difference bound $v_t,P_t$, hence $P_x,v_x$, so the speeds stay separated and Lipschitz at fixed mesh. In oblique time the second spatial derivative of a speed or source is its derivative in $\mathcal Z=(\mathcal Z_+,\mathcal Z_-)$ applied to $\mathcal Z_{xx}$ plus bounded terms in the state, its first derivatives and the smooth entropy profile. The diagonal equations give a linear system for $\mathcal Z_{xx}$ with bounded coefficients and forcing, so Gronwall's inequality gives continuation to $2T_*$.

\noindent\emph{Step 3 (Stationarity and limit).}
At $2T_*$, $t-\Gamma(x)\ge5$ on $(0,1)$. Since both speeds are at least $(1/\chi(b)+1/c)^{-1}>1/2$, the domain of dependence meets the trace only in the constant left tail. Uniqueness gives the stationary state with constant $P,v$ and entropy $\widetilde S(x)$. Behind $\Gamma$,
\begin{equation}
 P_x=-v_t\ge c|v_x|,\qquad \TV P+\TV v\lesssim b^6 .
\end{equation}
By the layer estimate after \eqref{eq:tracecont}, the interface terms are $[U]-\Gamma'[F]$ and $[\cE]-\Gamma'[Q]$ (outgoing minus incoming). At each cell shock the first vanishes and the second is nonpositive. By smooth dependence, the combined $L^1$ error from sampling and smoothing is $O(\TV U_\Gamma/N)$ in the conservation law and $O_{\cE,Q}(\TV U_\Gamma/N)$ in the entropy inequality. Over $\Delta t$ the $L^1$ change ahead of both shock positions is $O(b\Delta t)$ by the semigroup estimate. Behind both, $S_t=0$ and $\int |U_t|\dd x\lesssim \int(|P_x|+|v_x|)\dd x\lesssim b^6$. On the swept interval of length at most $\chi(b)\Delta t$, both states are within $Cb$ of $p$. Uniform Lipschitz continuity and spatial BV thus give compactness in $C([0,2T_*];L^1)$.

On each grid $S'$ differs from the backward middle-mean step function by a constant. By cell oscillation, smoothing $S'$ and replacing $S_*$ by its means cost $O((\TV S'+\TV S_*)/N)$ in $L^1$, so along a common subsequence with Proposition~\ref{prop:back} the limits differ by a constant $O(jb^3)$.

\noindent\emph{Step 4 (Scaling and total time).}
We scale the backward solution by \eqref{eq:units}, choosing $\mu$ to match pressures, $\log\mu+\gamma\log\lambda$ to remove the entropy offset and $z$ to match velocities. The factors are $1+O(b)$ and $z=O(b)$, preserving both bounds. The time is at most $(2j+6)T_*+2H$, hence $CjL$ in original units.
\end{proof}
\section{Backward construction}\label{sec:reverse}
To prove Proposition~\ref{prop:back}, we evolve from $p$ in reversed time $s\in[0,H]$. When a rightward shock splits, we weaken a contact formed earlier to compensate for the loss in entropy gain.
\subsection{Reverse evolution}\label{sub:rev}
We compose jumps by multiplication, using state matrices $Z$ and Lie algebra coordinates $(\xi_1,\xi_2,\xi_3)$ given by
\begin{equation}\label{eq:state}
 Z=\begin{pmatrix}h&\sqrt\gamma\,v&0\\0&1&0\\0&0&e^S\end{pmatrix},
 \qquad (\xi_1,\xi_2,\xi_3)\ \longleftrightarrow\
 \begin{pmatrix}\alpha\xi_1+\beta\xi_2&\xi_3&0\\0&0&0\\0&0&\xi_2\end{pmatrix}.
\end{equation}
Conjugation by $Z$ preserves this algebra, whose second coordinate is the $(3,3)$ entry. We use the Frobenius norm and the principal matrix logarithm near the identity. As $Z^{-1}\dd Z=(\dd q,\dd S,\sqrt\gamma\,\dd v/h)$, the generators at reversed speeds $c,0,-c$ are
\begin{equation}\label{eq:generators}
 \mathbf v_a=(1,0,-1),\qquad \mathbf v_k=(0,-1,0),\qquad \mathbf v_d=(-1,0,-1).
\end{equation}
For an acoustic shock of family $\lambda$, $m=|\Delta q|$ and $\Delta q=-\epsilon m$ with $\epsilon=-1$ for $a$ and $+1$ for $d$. By \eqref{eq:shock}, $Z_L^{-1}Z_R$ depends only on $\lambda,m$. Thus
\begin{equation}\label{eq:fieldbd}
 V_\lambda(m)=m^{-1}\log(Z_L^{-1}Z_R)\quad(m>0),\qquad V_\lambda(0)=\mathbf v_\lambda,\qquad |V_\lambda'(m)|\lesssim m .
\end{equation}
Indeed, interchanging states on the local Hugoniot curve reverses the signed parameter $-\epsilon\Delta q$ and inverts the ratio. Its logarithm is smooth and odd, so the quotient is smooth and even, with $V_\lambda(0)=\mathbf v_\lambda$ by \eqref{eq:generators} and $V_\lambda'(0)=0$. For $m>0$ its first two coordinates are $-\epsilon(1,d(m)/m)$.

We partition $[0,H)$ into steps $[t,t+\omega)$ and extend paths and masses continuously to $H$. The families have disjoint label sets. Each cell $I_r$ has a contact $r$ at $y_r$ and a rightward target $(n,r)$ for each leftward principal wave $1\le n\le N$. Each launch in Section~\ref{sec:motion} gives a rightward compensator and an ordinary leftward wave.

Label $\ell$ has centre $Y_\ell(s)$, mass $m_\ell(s)\ge0$ and density $q_\ell$, with $q$ reserved for $\log P$. Let $\phi$ be a smooth probability density supported in $(-1,1)$ with $\phi\ge1/2$ on $[-5/8,5/8]$. For $\lambda\in\{a,k,d\}$ we set
\begin{equation}
 q_\ell=m_\ell\phi_\ell,\qquad \phi_\ell=\delta_\ell^{-1}\phi((x-Y_\ell)/\delta_\ell),\qquad
 Q_\lambda=\sum_{\ell\in\lambda}q_\ell,\quad Q_\perp=\sum_{\nu\ne\lambda}Q_\nu ,
\end{equation}
where $\delta_\ell=\omega^5$ for acoustics and $2\omega$ for contacts ($c_r=0$). Thus $\int q_\ell\dd x=m_\ell$. In $Q_\perp$ we omit the family of the path or gap edges. Among the ordered initial rightward centres, $g_{\ell i}$ is the largest consecutive gap between $\ell,i\in a$ ($g_{\ell\ell}=0$). We split shocks continuously by setting
\begin{equation}\label{eq:blend}
 p_{\ell i}=H_0((\omega^4-g_{\ell i})/\omega^5-s/\sqrt\omega),\qquad
 R_\ell=V_a\Big(\sum_{i\in a}p_{\ell i}m_i\Big),
\end{equation}
where $H_0$ is smooth, strictly increasing from zero to one on $(0,1)$ and constant outside. Constants may depend on $\phi,H_0$. For $H\sqrt\omega+\omega\le1$, $p_{\ell\ell}=1$. Since $g_{\ell u}\le\max(g_{\ell j},g_{ju})$, the relation $p_{\ell u}>0$ partitions rightward labels into groups. We write $I$ for a group and $I_r$ for a cell. At a fixed point of the path update each group moves rigidly until it splits, so its $O_H(\omega^{-2})$ labels span $O_H(\omega^2)$. Contacts, ordinary and principal waves use $\mathbf v_k,\mathbf v_d,V_d(m_\ell)$ respectively.

With $V=4b$, speeds $c_\ell$ specified below and bars denoting averages on $(0,1)$, we require
\begin{align}
 \sum_\ell\sup_s m_\ell&\le2V,\qquad R=\sum_\ell q_\ell R_\ell,\qquad \Phi=\sum_\ell c_\ell q_\ell R_\ell ,\\
 Z(s,x)&=Z(p)+\int_0^1\int_y^x (ZR)(s,\xi)\dd\xi\dd y-\int_0^s\overline{Z\Phi}(t)\dd t .\label{eq:space}
\end{align}
For fixed paths and masses we solve for bounded continuous fields of the form \eqref{eq:state} on $[0,H]\times\mathbb R$ in a small closed uniform ball about $Z(p)$. The speeds \eqref{eq:vel} are Lipschitz in $Z$ and $\int(|R|+|\Phi|)\dd x\lesssim V$, so displacement and contraction factor are $O_H(V)$. Comparing times and absorbing the spatial term gives Lipschitz continuity in time at fixed mesh. The solution of \eqref{eq:space} satisfies $Z_x=ZR$ and, with $[A,B]=AB-BA$, a.e.
\begin{equation}\label{eq:compat}
 \mathfrak E=(Z_s+Z\Phi)Z^{-1},\quad
 \mathfrak E_x=Z(R_s+\Phi_x+[R,\Phi])Z^{-1},\quad \overline{\mathfrak E Z}=0 .
\end{equation}
For trial paths the kernel term $m_\ell(c_\ell-\dot Y_\ell)(\partial_x\phi_\ell)R_\ell$ in $R_s+\Phi_x$ vanishes at a fixed point of the path update, where $\dot Y_\ell=c_\ell$ a.e. For each label $\ell$ and rightward group $I$ of mass $m_I=\sum_{u\in I}m_u$ we set
\begin{equation}\label{eq:cutmean}
 L_\ell=\int Z(\partial_{m_\ell}R)Z^{-1}\dd x,\qquad
 m_I D_I=\sum_{\ell\in I}\int q_\ell Z(\partial_s R_\ell)Z^{-1}\dd x ,
\end{equation}
over $\mathbb R$, fixing centres in $\partial_{m_\ell}R$ and masses and initial gaps in $\partial_s R_\ell$, with $D_I=0$ if $m_I=0$. By \eqref{eq:fieldbd} columns differ by $O_H(V)$ from generators conjugated at $p$.

We pair labels $\ell\prec i$ in family order $a\prec k\prec d$. At a fixed point of the path and mass update, waves of the same family share a speed or generator wherever both densities are positive (Lemma~\ref{lem:separate}), whence
\begin{equation}
 -Z[R,\Phi]Z^{-1}=\sum_{\ell\prec i}\cB_{\ell i},\qquad
 \cB_{\ell i}=h(c_\ell-c_i)q_\ell q_i[R_\ell,R_i].
\end{equation}
For $\ell\in a$, $r\in k$, $i\in d$, only the third coordinates of $[R_\ell,R_i],[R_\ell,R_r],[R_r,R_i]$ can be nonzero. They tend respectively to $-2\alpha,-\beta,\beta$. With weights \eqref{eq:shares} we average the columns of nearby compensators ($L_a^*$) and ordinary waves ($L_d^*$). Set $\iota_{\ell i}=1$ if $\ell=(n,j)$ and $i=n$, irrespective of position, and zero otherwise. Let $\Pi_\rho$ project radially onto the closed Frobenius ball of radius $\rho\ge0$ about zero. In the region below we solve for each pair's acoustic and contact rates $f,g$. In row one $x\in I_r$ fixes $r$, and in rows two and three $r$ ranges over all contacts. Shared endpoints belong to the right cell, also in $\ind_{I_r}$. In rows one and two $\ell\in I$.
\begin{equation}\label{eq:rules}
\begin{aligned}
 (a,d):\quad &(L_\ell+L_d^*+\iota_{\ell i}(L_d^*-L_i))f+L_r g &&= \cB_{\ell i},\\
 (a,k):\quad &(L_\ell+L_d^*)f+L_r g &&= \cB_{\ell r}-\Pi_{|\cB_{\ell r}|/2}\big(\ind_{I_r}(x)q_\ell D_I\big),\\
 (k,d):\quad &(L_a^*+L_i)f+L_r g &&= \cB_{ri}.
\end{aligned}
\end{equation}
The \emph{projection loss} is the distance from $\ind_{I_r}q_\ell D_I$ to its projection in row two. Designated pairs give $2f,-f$ for $L_d^*,L_i$. Integrating the expanded coefficient of $L_j$ in $x$ and summing over pairs gives the signed rate for $j$, which may differ from $\dot m_j$ on trials. Since $(V_a)_1=1$, $(D_I)_1=0$ and the acoustic columns cancel in the first coordinate. In coordinates $(3,2)$ the matrix is $\operatorname{diag}(-2h_p,-1)+O_H(V)$. The radius $|\cB_{\ell r}|/2$ yields the respective bounds on $f$ and a common bound on $g$.
\begin{equation}\label{eq:allocations}
 f\asymp q_\ell q_i,\qquad f\asymp q_\ell q_r,\qquad
 -f\asymp q_r q_i,\qquad |g|\lesssim |f|.
\end{equation}
Among leftward waves only principal ones carry entropy, and $(V_a)_2$ averages the increasing function $d'$, so the first rule and product differentiation give
\begin{equation}\label{eq:fourbd}
 g=(L_\ell)_{33}f+\iota_{\ell i}\,d'(m_i)f,\qquad 0\le (L_\ell)_{33}\lesssim m_I^2 .
\end{equation}
For the rightward compensators in the last row we take minus the integral of the full signed rate from $s$ to $H$, including forward gains. For all other labels we add the integral from $0$ to $s$ to their initial mass, zero for contacts and ordinary waves. The positive part gives $\widetilde m_\ell$.
\subsection{The fixed point map}\label{sec:motion}

We set the rates to zero outside the region $x\in[-1/8,9/8]$,
\begin{equation}\label{eq:cone}
 x+|s-H/2|/2\le H/8.
\end{equation}
For launches alone we continue the uniform grid of mesh $\omega$ to $[-1,2]$. At the start $t$ of each step, for every cell centre $y$ such that $y+|t-H/2|/2\le H/8-3\omega$, a compensator passes through $(t,y)$ and an ordinary wave starts there. For $t\le s<t+\omega$, $L_a^*,L_d^*$ use shares normalized over these centres and proportional to
\begin{equation}\label{eq:shares}
 \ind_{|x-y|\le\sqrt\omega}H_0\left(\min_{1\le n\le N}|y-Y_n(t)|/\omega-1\right).
\end{equation}
Since $s-t\le\omega$, all centres in $[x-\sqrt\omega,x-4\omega]$ satisfy the launch condition. Of the eligible centres within $\sqrt\omega$ of $x$ at most $5N$ have cutoff factor below one, giving shares $O(\sqrt\omega)$ for fixed $N$. For a rightward group $I$ or a principal wave $I=\{n\}$ ($m_I=m_n$), we write $\mathcal J_I=[\min_{\ell\in I}Y_\ell-\omega^5,\max_{\ell\in I}Y_\ell+\omega^5]$ with left edge $x_I$. We denote by $\mathcal J$ the union of the rightward envelopes alone and define
\begin{equation}\label{eq:vel}
 c_I=-\epsilon c(Z(x_I))\chi(-\epsilon m_I)
 \exp\left(-\int_{\mathcal J\cap(-\infty,x_I)}
               \sum_{\ell\in d\cup k}q_\ell\big((1-\alpha)(R_\ell)_1-\beta(R_\ell)_2\big)\dd x\right),
\end{equation}
omitting the exponential for principal waves. The integrand depends only on paths and masses. When $Z_x=ZR$, it is precisely the transverse part of $(\log c)_x=(1-\alpha)q_x-\beta S_x$. Ordinary speeds are zero before launch and $-c(Z(Y_\ell))$ thereafter.

We retain zero-mass labels. Ordinary waves are active from launch to $H$ and all other paths on $[0,H]$. Contacts remain stationary. For $\ell\in I$, $c_\ell=c_I$ may differ from the trial derivative $\dot Y_\ell$. On the active interval the update through $(t,y)$ is
\begin{equation}\label{eq:updatepath}
 \widetilde Y_\ell(s)=y+\int_t^s c_\ell(u)\dd u,\qquad
 |\widetilde Y_\ell(0)|\le 2+3H/2\le2H .
\end{equation}
We use the initial point for principal waves and the launch point for ordinary waves and compensators. For target $(n,r)$ we impose $\widetilde Y_{(n,r)}(t)=y_r$ at the time $t$ defined by $Y_n(t)=y_r$, even if $t$ lies between mesh times.

Trial pairs $(Y,m)$ carry the uniform norm. We fix principal starts \eqref{eq:schedule}, compensator launch points and contacts, keeping ordinary waves at their launch points with zero mass until launch. Active acoustic secant slopes lie within $1/4$ of the nominal $\pm1$. We require $|Y_\ell(0)|\le2H$, $m_\ell\ge0$, $\sum_\ell\|m_\ell\|_\infty\le2V$ and a common Lipschitz bound $C_{\mathrm{Lip}}V^2/\omega^5$ on masses.

To see that this last bound is preserved, we sum the absolute rates using \eqref{eq:allocations} and the normalization of the shares. Since $\|\phi_\ell\|_\infty\lesssim\omega^{-5}$ and $\sum_\ell m_\ell\le2V$, the sum is bounded by $C\int(\sum_\ell q_\ell)^2\dd x\le C_{\mathrm{Lip}}V^2/\omega^5$ for a fixed $C_{\mathrm{Lip}}$. Taking the positive part preserves this bound.

\begin{lemma}\label{lem:map}
For fixed $N$ and sufficiently small $\omega$, the trial set is nonempty, compact and convex. Suppose the prescribed principal and target masses depend continuously on $(W_{0r})$ and trials, with sum at most $V$ (Lemma~\ref{lem:targets}). Then $(Y,m)\mapsto(\widetilde Y,\widetilde m)$ is a self-map jointly continuous in weights and trials, with a fixed point for each choice of weights.

Let $\ell\in\lambda$, $u\in\nu$, $\lambda\ne\nu$. On $[0,H]\times\mathbb R$ the first two integrals use the active intervals of a trial path $Y$ transverse to $\nu$ and of $\ell$, respectively. The third holds if $Y_\ell-Y_u$ covers $\{\delta_u v-\delta_\ell w:v,w\in\operatorname{supp}\phi\}$ while both are active. Here $I$ runs over rightward groups.
\begin{gather}
 \int Q_\nu(s,Y(s))\dd s\lesssim V,\qquad
 \iint\phi_\ell Q_\perp\dd x\dd s\le4V,\qquad
 \iint\phi_\ell\phi_u\dd x\dd s\ge\tfrac13 ,\label{eq:trans}\\
 \iint Q_\lambda Q_\nu\dd x\dd s\lesssim V^2,\qquad
 \sum_\ell\sup_s\widetilde m_\ell(s)\le V+CV^2 ,\label{eq:total}\\
 |D_I|\lesssim \sum_{\ell,u\in I}m_\ell m_u|\dot p_{\ell u}|,\qquad
 \int\sum_I\sum_{\ell\in I}m_\ell\big(\sqrt\omega|\partial_s R_\ell|+|R_\ell-V_a(m_I)|\big)\dd s
 \lesssim \sqrt\omega V^3 .\label{eq:cutbd}
\end{gather}
At any fixed point, total contact mass is $O(V^4)$ and $\|S-S_p\|_\infty\le C_HV^3$.
\end{lemma}

\begin{proof}
Nominal paths with zero masses satisfy the closed convex constraints. Arzel\`a--Ascoli gives compactness. While both paths are active, $Y_\ell-Y_u$ is strictly monotone with $1/2\le|\dot Y_\ell-\dot Y_u|\le3$ a.e., giving the upper bounds in \eqref{eq:trans} along translates. For the lower bound $(s,x)\mapsto(x-Y_\ell,x-Y_u)$ covers $\delta_\ell\operatorname{supp}\phi\times\delta_u\operatorname{supp}\phi$ with absolute Jacobian at most $3$. Both kernels have unit integral. Summing with mass suprema gives \eqref{eq:total} by the rate bounds.

At a fixed point a negative balance forces zero mass, leaving only births forwards or charges backwards. Since the balance starts nonnegative and cannot decrease while negative in the integration direction, the signed rate equals $\dot m_\ell$ a.e. Proportional terms give multipliers $e^{\pm CV}$ by transversality. For contact $r$ let $J_r$ integrate $g$ in \eqref{eq:fourbd} over $I_r$ within the cone, summed over acoustic pairs. Then
\[
 \dot m_r=J_r+\zeta_r m_r,\qquad J_r\ge0,\qquad
 |\zeta_r|\lesssim \int\phi_r(Q_a+Q_d)\dd x,\qquad \int_0^H|\zeta_r|\dd s\lesssim V ,
\]
with $\zeta_r=0$ at zero mass. Thus $\sum_r\int_0^H J_r\dd s\lesssim V^2\iint Q_aQ_d\dd x\dd s\lesssim V^4$. The multipliers give the same bound for total contact mass. Acoustic entropy components are $O(V^2)$, so $\|S_x\|_1+\|\Phi_{33}\|_1\lesssim V^3$. Averaging \eqref{eq:space} gives $|\overline{e^S}-e^{S_p}|\le C_HV^3$, yielding the claim by spatial variation.

By the generator bound, $|\partial_sR_\ell|\lesssim m_I\sum_{u\in I}m_u|\dot p_{\ell u}|$ at fixed masses. The generator error is at most $Cm_I$ times the mass in transition. This gives \eqref{eq:cutbd} since each transition lasts at most $\sqrt\omega$ with $\sqrt\omega|\dot p_{\ell u}|$ bounded.

For large $H$ the principal starts and slopes ensure passage through the grid. Passage times are $4/3$-Lipschitz in $Y_n$ for the uniform norm. As $Z-Z(p)=O_H(V)$, all active speeds differ from their nominal values by $O_H(V)$. This and \eqref{eq:total} give invariance, since waiting waves receive no mass before launch.

Under uniform convergence of trials, groups stabilize off finitely many cuts by strict decrease of the cutoff arguments. Envelope endpoints converge and unions converge in measure, so speeds converge a.e.\ at fixed $Z$. For the corresponding field operators $\mathcal T_j,\mathcal T$ in \eqref{eq:space} with fixed points $Z_j,Z$ and common contraction bound $\kappa<1$, uniform convergence of $R$ and dominated convergence give
\[
 (1-\kappa)\|Z_j-Z\|_\infty\le\|\mathcal T_j Z-\mathcal T Z\|_\infty\to0 .
\]
Thus terminal entropies and updated paths converge uniformly and speeds in $L^1$. Off cuts the columns and $D_I$ converge, even at zero mass since $|D_I|\le C_\omega m_I^2$. The averaging weights have positive denominators. The projections are continuous even at radius zero and the systems uniformly invertible. Dominated convergence of rates in $L^1$ and continuity of initial masses give uniform convergence of mass updates. Schauder's theorem applies.
\end{proof}

\subsection{Separation of waves}\label{sec:separate}

\begin{lemma}\label{lem:separate}
At a fixed point of Lemma~\ref{lem:map}, for fixed $N$ and sufficiently small $\omega$, distinct rightward groups remain separated and principal waves retain at least half their initial spacing. Ordinary waves with positive $H_0$ factor in \eqref{eq:shares} (including all of positive mass) stay separated from principal waves from launch onwards. We compare facing rightward edges from separation, principal left edges from time zero and the above ordinary centres from launch with principal left edges or with one another for simultaneous launches. For any such gap $[Y,Y+\delta]$, let $s_0$ maximize its width from the start of comparison to $s$. Then
\begin{equation}\label{eq:gapretention}
 \delta(s)\ge\delta(s_0)-C\int_0^{\delta(s_0)}\int_{s_0}^s Q_\perp(t,Y(t)+z)\dd t\dd z
 \ge(1-CV)\delta(s_0),
\end{equation}
and the ordinary waves satisfy
\begin{equation}\label{eq:localmass}
 \sup_x\sum_{\ell\ \text{ordinary}}\int_x^{x+4\omega^5} q_\ell(s,z)\dd z\lesssim \sqrt\omega V^2 .
\end{equation}
Near $[0,1]$ all acoustic densities vanish outside the cone \eqref{eq:cone}. There $Z(0,\cdot)=Z(p)$ and only contacts remain at $H$, with $S_*=S(H,\cdot)$ satisfying $-\partial_x S_*=Q_k(H)$.
\end{lemma}

\begin{proof}
We follow the facing edges of distinct rightward groups up to a first meeting. By rigidity and \eqref{eq:blend} the gap initially or just after a split is at least $\omega^4-H\omega^{9/2}-2\omega^5>0$.

An ordinary label with zero $H_0$ factor receives no starred birth, so proportional rates keep its mass zero. Ordinary waves may overlap but share a generator. For fixed $N$ the leftward comparisons start at distances at least $\omega-\omega^5$. We stop at $\omega/3$, so a principal wave on the left fits inside the gap since $2\omega^5<\omega/3$.

The increase in $-\epsilon\log c$ per unit mass of the same family is $1-\alpha+O(V^2)$. Since $\log\chi(\pm m)=\pm(1-\alpha)m/2+O(m^2)$, the gain across the left wave dominates its correction and the right correction helps. Ordinary waves have no correction. For rightward groups the exponential in \eqref{eq:vel} cancels transverse variation inside the left envelope. Thus in either direction only transverse variation in the gap can reduce its width. Integration along translates gives \eqref{eq:gapretention}, which keeps rightward gaps open and prevents stopping for leftward waves since $(1-CV)(\omega-\omega^5)>\omega/3$.

For each launch time at most one ordinary wave of positive mass contributes on an interval of length $4\omega^5$, since the centres must lie in an interval of length $6\omega^5<\omega/3$. Shares and multipliers thus give \eqref{eq:localmass} from $O(V^2)$ total ordinary births.

The $3\omega$ margin allows for an increase of at most $7\omega/4$ in \eqref{eq:cone} per step and for the acoustic radius. The left side decreases at rate at least $1/4$ forwards from ordinary births and backwards from compensator charges. Near $[0,1]$, \eqref{eq:schedule} gives $|s-H/2|\le C+C_HV$ for principal waves and targets. Thus all acoustic densities there vanish outside the cone, which misses this neighbourhood at $0,H$. Hence $R(0)=0$, $R(H)=Q_k(H)\mathbf v_k$ there. The initial mean and $Z_x=ZR$ give the endpoint claims.
\end{proof}

\subsection{Distribution of the targets}\label{sec:allocation}
Early crossings at $y_r$ can supply the contacts needed for subsequent splitting. Wave $1$ arrives last and ensures the required terminal drop.

We take $z_1=3,z_2=-1$, then each $z_n$ in the middle third of a longest gap. For principal waves and targets the prescribed mass $m_\ell^0=\widetilde m_\ell(0)$ agrees with $m_\ell(0)$ at a fixed point, though not necessarily on trials. For the $N$ principal waves,
\begin{equation}\label{eq:schedule}
 Y_n(0)=H/2+32z_n,\qquad m_n^0=b/n^2,\qquad M=\sqrt{\mu_0}\,b^3 ,
\end{equation}
so each principal wave crosses each $y_r$ once for large $H$. To offset the larger weights at early crossings we set
\begin{equation}\label{eq:oldtargets}
 \theta(s,x)=\left[\min_{1\le n\le N}\{z_n+(x-Y_n(s))_+/8\}-x\right]_{[1/N,4]},\qquad
 m^0_{(n,r)}=\frac{M(z_n-y_r)_+^8 W_r}{n^2(M^2+\sum_j W_j)} ,
\end{equation}
where $[1/N,4]$ indicates truncation. With the sum over unordered pairs of distinct labels in $a$, we set
\begin{equation}\label{eq:cellcost}
 \Lambda=\theta^{-8},\qquad W_r=W_{0r}+\omega\max_{0\le s\le H}\left[\Lambda(s,y_r)^2\sum_{\{\ell,u\}}m_\ell m_u|\dot p_{\ell u}|\phi\left(\frac{\min(Y_\ell,Y_u)-y_r}{\omega}\right)\right].
\end{equation}

\begin{lemma}\label{lem:targets}
For fixed $N$ and sufficiently small $\omega$, the data \eqref{eq:oldtargets}--\eqref{eq:cellcost} depend continuously on $(W_{0r})$ and the trials. The prescribed masses total at most $2\cdot4^8M\le2b$ for targets and $4b=V$ including principal waves. At any resulting fixed point, $\sum_r W_r\lesssim M^2$ and $\TV_{(0,1)} S_*\lesssim b^6$. At time $s$ we evaluate $q_r$ at $x\in I_r$ and $\Lambda$ at $y_r$. The bounds on $q_r$ hold after wave $n$ has fully crossed $(n,r)$. The bound on $D_I$ holds for each rightward group $I$ whose envelope meets $I_r$.
\begin{equation}\label{eq:amount}
 \omega q_r\gtrsim (m_n^0)^3m^0_{(n,r)}\gtrsim ((z_n-y_r)_+/n)^8W_r/\sqrt{\mu_0},\qquad \omega |D_I|\lesssim W_r/\Lambda^2 .
\end{equation}
Thus $-\partial_x S_*\ge W_{0r}/\omega$ on $I_r\cap(0,1)$. For such a group, if $\theta(s,y_r)>100/N$ then $|D_I(s)|\le C\sqrt{\mu_0}\,q_r(s,x)$ on $I_r$ and the projection is inactive. Where $\theta(s,y_r)\le100/N$, the space-time integral of the sum of projection losses is at most $CVN^{-16}\sum_r W_r$.
\end{lemma}

\begin{proof}
The ordered chain minimizes the largest step between two initial positions, since any chain crosses the largest intervening gap. Thus $g_{\ell u}$ varies by at most twice the maximal displacement, even at ties. At fixed mesh $\dot p_{\ell u}$ therefore varies continuously in the uniform norm, as does the expression maximized in \eqref{eq:cellcost} since $\theta\ge1/N$. This proves continuity. The denominator in \eqref{eq:oldtargets} dominates $\sum W_r$, so the targets cost at most $4^8M\sum_n n^{-2}\le2\cdot4^8M\le2b$ for small $b$. Principal waves cost less than $2b$. This verifies the hypotheses of Lemma~\ref{lem:map} on trials.

At a fixed point, pairs with $\dot p_{\ell u}\ne0$ move rigidly. When $Y_n(s)=x$, index $n$ attains the minimum defining $\theta(s,x)$ before truncation, since for $z_j<z_n$ wave $j$ lies at least $16(z_n-z_j)$ farther left by \eqref{eq:gapretention}. As $(5/2)/8<3/4$, $\Lambda$ is nonincreasing at fixed $x$ and nondecreasing along rightward paths. For fixed $N$ it varies by a factor $1+o(1)$ within $O(\sqrt\omega)$.

We distinguish weighted contact production from weighted variation,
\[
 A=\sum_r\int_0^H\Lambda(s,y_r)J_r\dd s,\qquad D_0=\sum_r\int_0^H\Lambda(s,y_r)|\dot m_r|\dd s.
\]
Since contacts start at zero and their weights never increase, each weighted mass is bounded by its contribution to $D_0$. Thus $\int|\zeta_r|\lesssim V$ gives $|D_0-A|\le CVD_0$ and $D_0\le2A$. For each target $\ell=(n,r)$ we stop counting, but continue its path, at the last overlap $s_\ell$ of the supports of $\phi_\ell,\phi_n$, even at zero mass. For compensators $s_\ell=H$. With $B=\sum_{\ell\in a}\sup_{0\le s\le s_\ell}\Lambda(s,Y_\ell)m_\ell(s)$ we claim
\begin{equation}\label{eq:sharetot}
 B\le C(M+VA).
\end{equation}
Indeed, when $Y_n(s)=y_r$ we have $\Lambda(s,y_r)\,(z_n-y_r)_+^8\le1$. Over the $O(\omega^5)$ overlap the weight changes by a factor $1+o(1)$, so the multipliers give at most $CM/n^2$ per principal wave. Along compensators monotonicity bounds weighted mass by future charges. Within $3\sqrt\omega$ of contact centres the weights are comparable, so integrating $Q_d$ along contact translates costs $CVD_0$ by transversality.

Let $m_*$ be the largest value of $\sup_s m_\ell(s)$ among the targets. Since $\max_r W_r\le\sqrt\omega(1+CN^{16}V^2)$ by \eqref{eq:cellcost} and the denominator is at least $M^2$, the multipliers give $m_*=O(\sqrt\omega)$ for fixed $N,b,\mu_0$. Groups only split, so a stopped target and any current partner were together at centre passage. Two stopped targets for one principal wave would then be together at the earlier passage, yet at least $\omega$ apart since the other moves towards a centre farther left. The $O_H(\omega^2)$ diameter permits at most $N$ stopped partners per label. Thus for $\mathcal J_I(s)$ meeting $I_r$, $\ell\in I$ and $\Lambda=\Lambda(s,y_r)$,
\[
 \Lambda m_I\lesssim B+N^9m_*,\qquad \Lambda (L_\ell)_{33}\lesssim \Lambda m_I^2\lesssim V(B+N^9m_*).
\]
In \eqref{eq:fourbd} the acoustic products integrate to $O(V^2)$, while designated crossings involve unstopped targets with $d'(m_i)\lesssim V^2$ and contribute $O(V^3M)$ by transversality. Thus, uniformly in $N,\omega$,
\begin{equation}\label{eq:terminalmass}
 A\le CV^3(M+VA+N^9m_*).
\end{equation}
For $CV^4\le1/2$, refining at fixed $N$ until $N^9m_*\le M$ gives $A\lesssim V^3M$, $B\lesssim M$. Since $\Lambda\ge4^{-8}$, $\TV_{(0,1)}S_*=\int_0^1 Q_k(H,x)\dd x\le\sum_r m_r(H)\lesssim D_0\lesssim V^3M=O(b^6)$.

We bound the maxima in \eqref{eq:cellcost} by sums of pairwise maxima. Each transition visits $O(1/\sqrt\omega)$ cells with $\omega|\dot p_{\ell u}|\lesssim \sqrt\omega$. Before either label stops, their weights are comparable, so the products of suprema sum to $O(B^2)$. Summing first over stopped partners costs $CN^{16}(Nm_*)\sum_\ell\sup_s m_\ell(s)=o(1)$ as $\omega\to0$ at fixed $N,b,\mu_0,H$. Once this is below $M^2$, adding the initial weights gives $\sum_r W_r\lesssim M^2$.

Designated kernels overlap only within $O(\omega^5)$ of the centre, inside the cell and cone. Since $d'(m_n)\asymp(m_n^0)^2$, integrating $d'(m_n)f$ over the complete crossing gives the first inequality for $q_r$ in \eqref{eq:amount} by \eqref{eq:trans} and the multipliers, since $\phi_r\ge1/(4\omega)$ on $I_r$. Substituting the prescribed masses gives the next inequality in the same chain since $M^2/(M^2+\sum_jW_j)\gtrsim 1$. If $\mathcal J_I(s)$ meets $I_r$, each $\ell\in I$ satisfies $|Y_\ell-y_r|\le\omega/2+\operatorname{diam}\mathcal J_I\le5\omega/8$. The lower bound on $\phi$ in \eqref{eq:cellcost} and \eqref{eq:cutbd} give the estimate for $D_I$.

Since $z_1-y_r\ge1$, the last wave supplies the required terminal slope for small $\mu_0$, as $W_r\ge W_{0r}$. Let $\mathcal J_I(s)$ meet $I_r$ and write $\theta=\theta(s,y_r)$. If $\theta>100/N$, we pick the first index with
\begin{equation}
 z_n\in[y_r+\theta/8,y_r+\theta/4],\qquad n\le1+96/\theta ,
\end{equation}
since each preceding insertion divides a gap of length at least $\theta/8$, at distance at least $\theta/24$ from earlier points in $[-1,3]$. Thus $(z_n-y_r)/n\gtrsim\theta^2$ and the wave lies at least $6\theta$ past the centre by definition of $\theta$. Cancelling $\theta^{16}W_r$ in the comparison in \eqref{eq:amount} when $W_r>0$ gives $|D_I|\le C\sqrt{\mu_0}\,q_r$. Since $|\cB_{\ell r}|\gtrsim q_\ell q_r$ for $\ell\in I$, small $\mu_0$ gives $q_\ell|D_I|\le|\cB_{\ell r}|/2$. The projection in \eqref{eq:rules} is therefore inactive. For $W_r=0$ we have $D_I=0$. For $\theta\le100/N$ we have $|D_I|\lesssim N^{-16}W_r/\omega$. Each loss is at most $q_\ell|D_I|$. We sum in $\ell$, integrate $Q_a$ in time by \eqref{eq:trans} and sum the cell integrals.
\end{proof}

\subsection{Passage to the limit}\label{sub:limit}
\begin{proof}[Proof of Proposition~\ref{prop:back}]
Lemmas~\ref{lem:map}--\ref{lem:targets} give a fixed point satisfying \eqref{eq:reverse}. Near $[0,1]$ all acoustic densities vanish outside the cone. For $\ell\in a$ and $\mu_j=\sum_{i\in a}p_{ji}m_i$,
\[
 \partial_{m_\ell}R=\phi_\ell R_\ell+\sum_{j\in a}q_j V_a'(\mu_j)p_{j\ell},\qquad
 \int|Z(\partial_{m_\ell}R)Z^{-1}|\dd x\lesssim (1+V\sum_jm_j)
\]
since $Z,Z^{-1}$ are bounded and $|V_a'|\lesssim V$. For principal waves we differentiate $m_\ell V_d(m_\ell)$. Other generators are constant. Let $r_j(s,x)$ be the coefficient of $L_j$ after expanding and summing \eqref{eq:rules} over pairs. Then $\dot m_j=\int r_j\dd x$ a.e. Since the shares sum to one, the absolute coefficients sum to at most $4|f|+|g|$ per pair. By \eqref{eq:allocations} and \eqref{eq:total},
\[
 \sum_{\text{pairs}}\int_0^H\int_{\mathbb R}(4|f|+|g|)\dd x\dd s
 \lesssim \iint(Q_aQ_d+Q_aQ_k+Q_kQ_d)\dd x\dd s\lesssim V^2 .
\]
Let $G$ be the sum of three spatial primitives, the first two taken from $-\infty$ before restriction to $(0,1)$. The first integrates $\sum_j(\dot m_jZ(\partial_{m_j}R)Z^{-1}-r_jL_j)$. Each interaction contributes zero integral by \eqref{eq:cutmean}. Its support has diameter $O_H(\sqrt\omega)$ by \eqref{eq:shares} and the group diameters, even for starred columns. The preceding bounds thus give a space-time $L^1$ cost $O_H(\sqrt\omega V^2)$.

With $I$ ranging over rightward groups, the second integrates $\sum_I\sum_{\ell\in I}q_\ell(Z(\partial_sR_\ell)Z^{-1}-D_I)$. Each group has zero integral by \eqref{eq:cutmean} over length $O_H(\omega^2)$. By \eqref{eq:cutbd} and $\int|\dot p_{\ell u}|\le1$ the total $L^1$ norm is $O(V^3)$, so the primitive has $L^1$ norm $O_H(\omega^2V^3)$ even across an endpoint.

The third integrates $\sum_I\sum_{\ell\in I}(q_\ell D_I-\Pi_{|\cB_{\ell r}|/2}(q_\ell D_I))$ from zero, using $r$ on $I_r\cap(0,1)$. Lemma~\ref{lem:targets} bounds both integrand and primitive by $CVN^{-16}M^2$ in space-time $L^1$. By \eqref{eq:rules}, $\sum_jr_jL_j$ plus the sum of the projections equals $-Z[R,\Phi]Z^{-1}$ on $(0,1)$, both sides vanishing outside the cone. Thus $\dot Y_\ell=c_\ell$ and \eqref{eq:compat} give $G_x=\mathfrak E_x$. The mean condition yields
\begin{equation}\label{eq:strong}
 \mathfrak E=G-\overline{GZ}\,(\bar Z)^{-1},\qquad
 \|\mathfrak E\|_{L^1((0,H)\times(0,1))}\le C_H V(\sqrt\omega+N^{-16}) .
\end{equation}

We recover $U(Z)$ by \eqref{eq:state} and \eqref{eq:lag} with $S=\log Z_{33}$, $q=(\log h-\beta S)/\alpha$, $\tau=h^2e^{-q}$. We differentiate $\Psi_\zeta(Z)=F(U(Z))+\zeta U(Z)$ at fixed $\zeta\in\mathbb R$ before setting $\zeta=c_\ell$. Continuity across cuts and launches gives
\begin{equation}\label{eq:weakbalance}
 U_s-F(U)_x=D_ZU[\mathfrak E Z]-\sum_\ell q_\ell D_Z\Psi_{c_\ell}(Z)[ZR_\ell].
\end{equation}
Contacts contribute zero. We extend $\psi\in C_c^1((0,H)\times(0,1))$ with $\|\psi\|_{C^1}\le1$ by zero. Replacing $\psi$ by $\psi(s,x_I)$ on each rightward or principal envelope gives an error of at most $Cm_I\operatorname{diam}\mathcal J_I$, hence $O_H(\omega^2V)$ in all. On a rightward envelope let $\mathcal D=V_a(m_I)$ and on a principal one let $\mathcal D=V_d(m_I)$. With $\sigma(x)=\int_{\inf\mathcal J_I}^x\sum_{\ell\in I}q_\ell(z)\dd z$ and endpoint values $Z_L,Z_R$ on $\mathcal J_I$, comparison with the ideal shock gives
\begin{equation}
 Z_R-Z_Le^{m_I\mathcal D}=\int_{\mathcal J_I} (Ze^{(m_I-\sigma)\mathcal D})_x\dd x
 =\int_{\mathcal J_I} Z(R-\sigma'\mathcal D)e^{(m_I-\sigma)\mathcal D}\dd x.
\end{equation}
Transverse terms in the flux jump are bounded by their mass in the envelope, the integrated generator error is $O(\sqrt\omega V^3)$ by \eqref{eq:cutbd}, and Rankine--Hugoniot leaves at most $Cm_I$ times the speed error for the pure jump. Since consecutive centres in a group remain within $\omega^4$, \eqref{eq:trans} gives
\[
 \int_0^H\int_{\mathcal J}(Q_d+Q_k)\dd x\dd s
 \le\sum_{\ell\in a}\int_{-2\omega^4}^{2\omega^4}\int_0^H
 (Q_d+Q_k)(s,Y_\ell(s)+z)\dd s\dd z\le C_H\omega^2V ,
\]
so the speed errors in \eqref{eq:vel}, weighted by $m_I$ and summed over groups, integrate in time to $O_H(\omega^2V^2)$ since $\sum_I m_I\le2V$. Principal waves have radius $\omega^5$ and no exponential correction.

For ordinary waves of positive mass, $D_Z\Psi_{c_\ell}(Z)[Z\mathbf v_d]$ vanishes at the centre. No principal wave meets the support. By \eqref{eq:localmass} the ordinary waves contribute $O(\sqrt\omega V^2)$ to the oscillation of $Z$. The transverse contribution integrates to $O(\omega^5 V)$ in time. Summing with mass suprema gives $O_H(V\sqrt\omega)$ for the wave term in \eqref{eq:weakbalance} against $\psi$. With \eqref{eq:strong} the full residual is $O_H(V(\sqrt\omega+N^{-16}))$. Since $\|\Phi(s,\cdot)\|_{L^1(\mathbb R)}\lesssim V$ and $c_\ell(R_\ell)_{33}\ge0$,
\begin{equation}
 \|U(s_2)-U(s_1)\|_{L^1(0,1)}\le CV|s_2-s_1|+C\|\mathfrak E\|_{L^1((0,H)\times(0,1))},\qquad S_s=\mathfrak E_{33}-\Phi_{33}\le\mathfrak E_{33}.
\end{equation}
As $N\to\infty$ with $\omega$ sufficiently small at each $N$, \eqref{eq:strong} and BV compactness at dyadic times give a diagonal limit in $C([0,H];L^1)$. It satisfies conservation and has nondecreasing entropy in physical time. Lemma~\ref{lem:adm} gives all convex entropy inequalities, and endpoint traces pass to the limit. This proves Proposition~\ref{prop:back} and hence the main results.
\end{proof}

\section*{Acknowledgments}
The authors used OpenAI's ChatGPT and Codex to help search the literature, develop and check proofs, and draft and revise the manuscript. They also used Google Antigravity for language editing. The authors take full responsibility for the content of this paper.

The Lean~4 formalization of the main results is available at\newline
\url{https://github.com/liuzhaobo-site/glass-euler-lean/releases/tag/v1.0.0}.


\begin{thebibliography}{00}
\hypersetup{urlcolor=black}
\raggedright
\bibitem{AFP}
L.~Ambrosio, N.~Fusco and D.~Pallara.
\emph{Functions of Bounded Variation and Free Discontinuity Problems}.
Oxford University Press, 2000.

\bibitem{AC}
F.~Ancona and G.~M.~Coclite.
On the attainable set for Temple class systems with boundary controls.
\emph{SIAM J. Control Optim.} \textbf{43}~(2005),~2166--2190.

\bibitem{AM}
F.~Ancona and A.~Marson.
On the attainable set for scalar nonlinear conservation laws with boundary control.
\emph{SIAM J. Control Optim.} \textbf{36}~(1998),~290--312.

\bibitem{BJ}
P.~Baiti and H.~K.~Jenssen.
On the front-tracking algorithm.
\emph{J.~Math. Anal. Appl.} \textbf{217}~(1998),~395--404.

\bibitem{BB}
S.~Bianchini and A.~Bressan.
Vanishing viscosity solutions of nonlinear hyperbolic systems.
\emph{Ann. of Math.} (2) \textbf{161}~(2005),~223--342.

\bibitem{B92}
A.~Bressan.
Global solutions of systems of conservation laws by wave-front tracking.
\emph{J.~Math. Anal. Appl.} \textbf{170}~(1992),~414--432.

\bibitem{BLN}
A.~Bressan.
\emph{Lecture Notes on Hyperbolic Conservation Laws}.
Penn State University, 26~May~2009.

\bibitem{BC}
A.~Bressan and G.~M.~Coclite.
On the boundary control of systems of conservation laws.
\emph{SIAM J. Control Optim.} \textbf{41}~(2002),~607--622.

\bibitem{BCP}
A.~Bressan, G.~Crasta and B.~Piccoli.
Well-posedness of the Cauchy problem for $n\times n$ systems of conservation laws.
\emph{Mem. Amer. Math. Soc.} \textbf{146}~(2000), no.~694.

\bibitem{BD}
A.~Bressan and C.~De~Lellis.
A remark on the uniqueness of solutions to hyperbolic conservation laws.
\emph{Arch. Ration. Mech. Anal.} \textbf{247}~(2023), Art.~106.

\bibitem{BG}
A.~Bressan and G.~Guerra.
Unique solutions to hyperbolic conservation laws with a strictly convex entropy.
\emph{J.~Differential~Equations} \textbf{387}~(2024),~432--447.

\bibitem{BLY}
A.~Bressan, T.-P.~Liu and T.~Yang.
$L^1$ stability estimates for $n\times n$ conservation laws.
\emph{Arch. Ration. Mech. Anal.} \textbf{149}~(1999),~1--22.

\bibitem{CEJ}
G.~Chen, E.~E.~Endres and H.~K.~Jenssen.
Pairwise wave interactions in ideal polytropic gases.
\emph{Arch. Ration. Mech. Anal.} \textbf{204}~(2012),~787--836.

\bibitem{Cor}
J.-M.~Coron.
\href{https://www.numdam.org/item/SEDP_1992-1993____A14_0/}{Return method: application to controllability}.
\emph{S\'em. \'Equ. D\'eriv. Partielles}, \'Ecole Polytechnique (1992--1993), Exp.~XIV, pp.~1--11.

\bibitem{CGW}
J.-M.~Coron, O.~Glass and Z.~Wang.
Exact boundary controllability for 1-D quasilinear hyperbolic systems with a vanishing characteristic speed.
\emph{SIAM J. Control Optim.} \textbf{48}~(2009/10), no.~5,~3105--3122.

\bibitem{Daf}
C.~M.~Dafermos.
\emph{Hyperbolic Conservation Laws in Continuum Physics}.
1st~ed., Grundlehren Math. Wiss.~\textbf{325}, Springer, Berlin, 2000.

\bibitem{DL}
F.~Dubois and P.~G.~LeFloch.
Boundary conditions for nonlinear hyperbolic systems of conservation laws.
\emph{J.~Differential~Equations} \textbf{71}~(1988),~93--122.

\bibitem{G07}
O.~Glass.
On the controllability of the 1-D isentropic Euler equation.
\emph{J.~Eur. Math. Soc.} \textbf{9}~(2007),~427--486.

\bibitem{G12}
O.~Glass.
Some questions of control in fluid mechanics.
In \emph{Control of Partial Differential Equations}, Lecture Notes in Math.~\textbf{2048},
Springer, 2012, pp.~131--206.

\bibitem{G14}
O.~Glass.
On the controllability of the non-isentropic 1-D Euler equation.
\emph{J.~Differential~Equations} \textbf{257}~(2014),~638--719.

\bibitem{Gli}
J.~Glimm.
Solutions in the large for nonlinear hyperbolic systems of equations.
\emph{Comm.~Pure Appl. Math.} \textbf{18}~(1965),~697--715.

\bibitem{Lax}
P.~D.~Lax.
Hyperbolic systems of conservation laws II.
\emph{Comm.~Pure Appl. Math.} \textbf{10}~(1957),~537--566.

\bibitem{LY}
T.~Li and L.~Yu.
\href{https://doi.org/10.1051/cocv/2017072}{Local exact boundary controllability of entropy solutions to linearly degenerate quasilinear hyperbolic systems of conservation laws}.
\emph{ESAIM Control Optim. Calc. Var.} \textbf{24}~(2018),~793--810.

\bibitem{Liu}
T.-P.~Liu.
The Riemann problem for general systems of conservation laws.
\emph{J.~Differential~Equations} \textbf{18}~(1975),~218--234.

\bibitem{Vol}
A.~I.~Vol'pert.
The spaces $BV$ and quasilinear equations.
\emph{Math. USSR-Sb.} \textbf{2}~(1967),~225--267.

\bibitem{Wag}
D.~H.~Wagner.
Equivalence of the Euler and Lagrangian equations of gas dynamics for weak solutions.
\emph{J.~Differential~Equations} \textbf{68}~(1987),~118--136.

\end{thebibliography}
\end{document}